\documentclass[12pt,reqno]{amsart}

\usepackage{amssymb,amsmath,amsfonts,amsthm,graphicx,euscript}
\usepackage{enumitem,mathtools}

\usepackage{txfonts}

\usepackage[numbers,sort&compress]{natbib}
\usepackage[hidelinks]{hyperref}

\hypersetup{
    bookmarksnumbered=true,
    colorlinks=false,
    pdfborder={0 0 1},
    linkcolor=black,
    citecolor=green,
    urlcolor=magenta,
}

\usepackage{xcolor}
\newcommand{\dv}{\mathop{\mathrm{div}}\nolimits}
\newcommand{\curl}{\mathop{\mathrm{curl}}\nolimits}
\newcommand{\supp}{\mathop{\mathrm{supp}}\nolimits}

\allowdisplaybreaks
\numberwithin{equation}{section}

\makeatletter
\def\section{\@startsection{section}{1}{\z@}{.7\linespacing\@plus\linespacing}{.5\linespacing}{\normalfont\bfseries\centering}}
\makeatother
\newtheoremstyle{boldhead}{6pt plus 2pt}{6pt plus 2pt}{\itshape}{}{\bfseries}{.}{.5em}{\thmname{#1}\thmnumber{ #2}\thmnote{ \textbf{(#3)}}}
\theoremstyle{boldhead}
\newtheorem{thm}{Theorem}[section]
\newtheorem{prop}[thm]{Proposition}
\newtheorem{lemma}[thm]{Lemma}

\newtheorem{definition}[thm]{Definition}
\newtheorem{remark}[thm]{Remark}

\def\ee{\epsilon}
\def\Dd{\Delta}
\def\na{\nabla}
\newcommand{\p}{\partial}
\newcommand{\PP}{\mathbb P}
\def\R{\mathbb{R}}
\def\Z{\mathbb{Z}}

\newcommand{\beq}{\begin{equation}}
	\newcommand{\eeq}{\end{equation}}

\makeatletter
\@namedef{subjclassname@2020}{\textup{2020} Mathematics Subject Classification}
\makeatother


\begin{document}

\title[Global large solutions of the viscoelastic system]{A class of global large solutions to the incompressible viscoelastic system}

\author[Yichen Dai, Guangke Wang, Yong Wang and Jiahong Wu]{Yichen Dai$^{1}$, Guangke Wang$^{2}$, Yong Wang$^{3\ast}$  and Jiahong Wu$^{4}$}

\address{$^1$ School of Science, Jimei University, Xiamen, Fujian 361021, China}
\email{yichendai0613@163.com}

\address{$^2$ School of Science, Jimei University, Xiamen, Fujian 361021, China}
\email{jmuwangguangke@163.com}

\address{$^3$ School of Mathematical Sciences, Key Laboratory of Mathematical Foundation and Computation in Nonlinear Sciences of Guangdong Higher Education Institutes, South China Normal University, Guangzhou, Guangdong 510631, China}
\email{wangyongxmu@163.com}

\address{$^4$ Department of Mathematics, University of Notre Dame, Notre Dame, IN 46556, USA}
\email{jwu29@nd.edu}

\thanks{$^\ast$Corresponding author: Yong Wang (wangyongxmu@163.com).}

\vskip .2in
\begin{abstract}
We construct a new class of global, unique solutions of the incompressible
viscoelastic system in $\R^d$, $d=2,3$, a system whose deformation-gradient
equation has neither damping nor diffusion. The initial velocity can be
arbitrarily large both in the critical space $\dot B^{d/2-1}_{2,1}$ and in the
energy space $L^2$, while all physical parameters are fixed. Although the
initial deformation is close to the identity, the deformation gradient itself
becomes large in its critical norm along the flow, so these solutions
genuinely leave the small-data regime. The key new idea is to absorb the
large, non-perturbative stretching into a coupled velocity--deformation
background governed by a damped wave equation, instead of treating it as a
forcing. The stability of this large background is proved by multiplier
and commutator estimates that exploit its two different sizes (small in
Fourier $L^1$, large in $L^2$), a derivative-refined cross energy, and the
Piola and curl identities. No smallness of the amplitude of the large
velocity is required, and the admissible perturbations fill a ball whose
radius does not shrink with the profile. To the best of our knowledge, these
data are not covered by any existing global result for this system.
\end{abstract}
\maketitle

\section{Introduction}
\label{sec:introduction}

\subsection{\texorpdfstring{The large-data problem for viscoelastic fluids}{The large-data problem for viscoelastic fluids}}
Viscoelastic fluids combine viscous flow with an elastic response to
deformation. Their mathematical description couples the momentum balance
to the evolution of an internal deformation variable. We consider the
incompressible viscoelastic system
\begin{equation}\label{eq:model}
\begin{cases}
\p_tu+u\cdot\na u-\mu\Delta u+\na p
=\eta\dv (FF^\top),\\
\p_tF+u\cdot\na F=(\na u)F,\\
\dv u=0,
\end{cases}
\quad x\in\R^d,\quad t>0,\quad d=2,3,
\end{equation}
with initial data $(u,F)|_{t=0}=(u_0,F_0)$. Here $u$ is the
velocity, $p$ the pressure, and $F$ the deformation gradient;
$\mu>0$ and $\eta>0$ are the viscosity and elasticity parameters.
{We use $(\na u)_{ij}=\p_j u_i$ and
$(\dv A)_i=\p_jA_{ij}$.}
The elastic energy is quadratic in $F$, giving the Hookean stress
$FF^\top$. This deformation-gradient formulation describes
incompressible viscoelastic motion without an artificial damping or
diffusion term in the equation for $F$; see \cite{LinLiuZhang}.

The absence of direct deformation dissipation is the central analytical
difficulty. Viscosity regularizes $u$, but the deformation gradient is
transported and stretched by the velocity. Even at the linearized
level, controlling $F-I$ requires an estimate that uses its coupling
with $u$. A separate parabolic estimate for the velocity and a
transport estimate for the deformation do not by themselves produce
the time-integrable deformation norm required by the nonlinear stress.

The small-data theory has been developed in several complementary
settings. Lin, Liu and Zhang \cite{LinLiuZhang} established local
classical solvability and global results for sufficiently small initial
data without adding a damping mechanism to the deformation equation.
Lei, Liu and Zhou \cite{LeiLiuZhou} developed global small-data estimates
using the intrinsic structure of the incompressible viscoelastic
system; see also Chen and Zhang \cite{ChenZhang}. At critical regularity,
Qian \cite{Qian} established well-posedness in critical spaces, and Zhang and Fang \cite{ZhangFang} proved local well-posedness and global small-data existence in homogeneous
Besov spaces, with the velocity at the Navier-Stokes critical index
and one additional derivative for the deformation. Their critical
$L^p$ theory \cite{ZhangFangLp} further enlarged the functional
framework. These works demonstrate that viscosity can indirectly
control the elastic component when the perturbation of the equilibrium
is sufficiently small and the geometric compatibility conditions are
used. For other related results on viscoelastic flows, see \cite{BreschPrangeSIMA,CaiLeiLinMasmoudi2019,ChenZhu2023,CuiHu2022,HuHuangFreeBoundary,HuLinDiscontinuous,HuOuWangYang2023,HuWuSIMA,JiangJiangWuStability,JiangLiuZhaoBenard}.

The global regularity problem for general large initial data remains
open, even in two dimensions; see the discussion in
\cite{JiangJiangLarge}. This should be distinguished from
global results for specially structured large data. Fang, Zhang and Zi
\cite{FangZhangZiDispersive} used the low-frequency dispersive structure
of the incompressible viscoelastic system to construct global solutions
with large low-frequency initial velocity. Jiang and Jiang
\cite{JiangJiangLarge} obtained global strong solutions in a periodic
domain, allowing large initial velocity when the elasticity coefficient
is sufficiently large. A further class of large data for equations
related to \eqref{eq:model} is treated in \cite{ZhangLarge}. For the
Navier-Stokes equations, finite-energy global solutions with arbitrarily
large critical norms were constructed in \cite{LeiLinZhou}. For related Oldroyd-B-type models,
Fourier-localization constructions also yield classes of global large
solutions; see \cite{DaiTanWu}. The deformation-gradient equation
in \eqref{eq:model}, however, has neither the independent diffusion
nor the relaxation term present in some of those stress formulations.

This distinction matters. For Oldroyd-B models, global well-posedness
without a damping mechanism in the stress equation was obtained for small
data in \cite{ZhuOldroyd,ChenHao}, and models with only partial or
fractional dissipation were treated, again for small data, in
\cite{ConstantinWuZhaoZhu,WuZhao,ZhaoWuOldroyd}; see also
\cite{ElgindiRousset}. In these works the coupling between the velocity
and the stress compensates for the missing dissipation, in several cases
through a hidden wave structure. Large solutions of Oldroyd-B-type models
are known in settings where the stress equation carries its own damping or
dissipation \cite{FangZiLarge,DaiTanWu,LiangLiZhai}. The present paper
shows that the hidden wave mechanism can be pushed beyond the small-data
regime for the deformation-gradient system \eqref{eq:model} itself, in
which the stretching term $(\na u)F$ is present and no dissipation of any
kind acts on $F$.

Our purpose is to approach the large-data problem by prescribing
a suitable structure of the initial velocity, rather than requiring
its critical norm to be small. We keep $\mu$ and $\eta$ fixed and
concentrate the Fourier support of the background velocity in a thin
region of a fixed annulus away from the origin. This allows a large
critical norm to coexist with small Fourier $L^1$ size. The motivation
is to turn this separation of sizes into a stability argument that
overcomes the lack of direct dissipation of $F$. In particular, the
large source $\na U$ generated by a velocity background must be
incorporated into a coupled deformation background before the
perturbation is estimated.

Our main result, Theorem~\ref{thm:large}, can be summarized as follows.
Fix $d\in\{2,3\}$ and $\mu,\eta>0$. For every sufficiently small $\ee>0$
there is an explicit divergence-free profile $U_0=U_0^\ee$ with
\begin{align*}
c a_0\log(1/\ee)&\le\|U_0\|_{\dot B^{d/2-1}_{2,1}}\le C a_0\log(1/\ee),\\
c a_0\log(1/\ee)&\le\|U_0\|_{L^2}\le C a_0\log(1/\ee)
\longrightarrow\infty\qquad(\ee\to0),
\end{align*}
such that every compatible initial datum
\[
u_0=U_0+v_0,\qquad F_0=I+\tau_0,\qquad
\|v_0\|_{\dot B^{d/2-1}_{2,1}}
+\|\tau_0\|_{\widetilde B^{d/2,\infty}_\rho}\le c,
\]
generates a unique global solution of \eqref{eq:model} in the critical
class. Here $a_0>0$ is an arbitrary fixed amplitude, and the radius
$c>0$ of the admissible perturbations depends neither on $\ee$ nor on $a_0$.
The size of the velocity grows logarithmically in the inverse thickness
$1/\ee$ of its Fourier support, and no parameter of the system is taken
large or small.

\subsection{\texorpdfstring{Novelty and main contributions}{Novelty and main contributions}}
\label{subsec:novelty}
The solutions constructed here leave the small-data regime in a strong
sense, and their construction requires ideas that are absent from the
small-data theory. We highlight four points.

\emph{(1) Large velocity in the critical space and in the energy space,
with fixed parameters.} The initial velocity is unbounded in
$\dot B^{d/2-1}_{2,1}$ and, simultaneously, in $L^2$, so that the initial
kinetic energy is arbitrarily large. Its Fourier support lies in the fixed
annulus $1\le|\xi|^2\le2$: the largeness is produced neither by high
oscillations nor by low frequencies, and $\mu$ and $\eta$ are arbitrary
fixed positive numbers. The result holds in the whole space, in dimensions
two and three alike, for the deformation-gradient system \eqref{eq:model}
without any damping or diffusion in the equation for $F$.

\emph{(2) The deformation gradient itself becomes large.} Although $F_0$
is close to the identity, the stretching term $(\na u)F$ is driven by the
large velocity gradient and is not perturbative. In our solutions
$F(t)-I=E(t)+\tau(t)$, where $\tau$ stays small and the background satisfies
$E(t)=t\,\na U_0+O(t^2\|U_0\|_{L^2})$ in $L^2$ for small $t$. Hence
$\|F(t)-I\|_{\dot B^{d/2}_{2,1}}\gtrsim a_0\log(1/\ee)$ at times of order
one: the solution passes through states that are large in the critical
norms of both the velocity and the deformation, far outside the range of
any small-data theorem.

\emph{(3) A coupled large background instead of a forcing.} The key new
idea is to solve the linear system \eqref{eq:background} for the velocity
and the deformation \emph{jointly}. The background deformation $E$ absorbs
the large source $\na U$; the pair $(U,E)$ obeys a damped wave equation,
decays exponentially on the fixed annulus, and leaves in the perturbation
system only mixed terms and quadratic pure-background defects of size
$\ee^{(d-1)/2}a_0^2\log^2(1/\ee)$. This is the essential difference from
the Fourier-localization construction for Oldroyd--B-type models in
\cite{DaiTanWu}, where the stress background is zero and the stress
equation is itself dissipative. Here the large background is generated by
the flow, and its equation has no dissipation at all.

\emph{(4) Estimates that see the two sizes of the background.} The
background $E$ is small in Fourier $L^1$, of order
$\ee^{(d-1)/2}a_0\log(1/\ee)$, but large in $L^2$, of order
$a_0\log(1/\ee)$. The standard Besov product laws would charge the large
norm. We prove annular multiplier estimates
(Lemma~\ref{lem:annular-two-size}) whose coefficient is
$\|\widehat E\|_{L^1}$ for high-frequency inputs and an interpolated
quantity for low-frequency inputs, with a logarithmic correction in
dimension two; this coefficient tends to zero with $\ee$. These estimates
yield a Hodge reconstruction of $\tau$ from the effective variable $g$ that
tolerates a large background (Lemma~\ref{lem:localized-hodge-before}). They
are combined with a derivative-refined cross energy
\eqref{eq:derivative-energy}, in which the common transport cancels and
the viscosity of the velocity produces the full hybrid dissipation of $g$.
The velocity background $U$ has the same two sizes, and we treat it in
the same way. In the advection term $v\cdot\na U$, in the stretching term
$(\na U)\tau$ and, most importantly, in all transport and multiplier
commutators with $U\cdot\na$ (Lemma~\ref{lem:annular-commutator}), the
coefficient is $\|\widehat U\|_{L^1}$ or the interpolated quantity, never
$\|U\|_{\dot B^{d/2+1}_{2,1}}$. Consequently the time integral of the
Gronwall coefficient \eqref{eq:background-multiplier} tends to zero with
$\ee$, although $\int_0^\infty\|U\|_{\dot B^{d/2+1}_{2,1}}dt$ may be of order
$a_0\log(1/\ee)$. This is why no smallness of the amplitude $a_0$ is needed,
and why the admissible perturbations fill a ball whose radius is independent
of $\ee$.

To the best of our knowledge, the data of Theorem~\ref{thm:large} are
not covered by the existing global results for \eqref{eq:model}; precise
comparisons with \cite{ZhangFangLp,FangZhangZiDispersive,WangXinYangYuan,ZhuCone}
are given in Section~\ref{subsec:comparison}. The global regularity
problem for general large data remains open. Our result identifies a
concrete mechanism, and a concrete family of large data, for which the
absence of dissipation in the deformation equation can be overcome.

\subsection{\texorpdfstring{Setting and main result}{Setting and main result}}
\label{subsec:setting}
We work with physically compatible initial data. Besides
$\dv u_0=0$, we impose $\det F_0=1$ and the Piola
condition
\begin{equation}\label{eq:piola}
\dv F_0^\top=0.
\end{equation}
The columns of $F_0$ also satisfy
\begin{equation}\label{eq:commuting-columns}
(F_0)_{\ell j}\p_\ell(F_0)_{ik}
-(F_0)_{\ell k}\p_\ell(F_0)_{ij}=0.
\end{equation}
These identities are preserved by the evolution, so that in particular
$\dv F^\top=0$ for all later times; see \cite{ZhangFang}.
Writing $Z=F-I$, the commuting-column condition becomes
\begin{align*}
\p_kZ_{ij}-\p_jZ_{ik}
=Z_{\ell j}\p_\ell Z_{ik}
-Z_{\ell k}\p_\ell Z_{ij}.
\end{align*}
The Piola condition also gives
\begin{equation}\label{eq:stress}
\dv (FF^\top)
=\dv Z+\dv (ZZ^\top).
\end{equation}
Thus the linear velocity--deformation coupling and the nonlinear
divergence structure can be treated together.

{We use the homogeneous Besov spaces $\dot B^s_{2,1}$ and the hybrid
spaces $\widetilde B^{d/2,q}_\rho$ defined precisely in
Section~\ref{sec:preparation}.} The energy norm ($q=\infty$) and the
dissipation norm ($q=1$) of the hybrid spaces measure, respectively, the indices
$(d/2-1,d/2)$ and $(d/2+1,d/2)$ at low and high frequencies.
The parameter $\rho>0$ is fixed independently of $\mu$ and $\ee$.

We now specify the large-data structure. Let $0<\ee<1$ and
introduce the thin annular set
\begin{align*}
\mathcal D_d=
\Big\{\xi\in\R^d:1\le|\xi|^2\le2,\
|\xi_i-\xi_j|\le\ee,\,\text{for}\,1\le i<j\le d\Big\}.
\end{align*}
Its measure is comparable to $\ee^{d-1}$. Choose a real even smooth
cutoff supported in this set, equal to one on the smaller annular
region specified in Section~\ref{sec:frequency-profiles}, and bounded
between zero and one. With a fixed amplitude $a_0>0$, define
\begin{align}\label{eq:intro-profiles}
\widehat{\psi_0^\ee}(\xi)
&=a_0\ee^{-1/2}\log(1/\ee)\chi_1^\ee(\xi),
& U_0&=(\p_2\psi_0^\ee,-\p_1\psi_0^\ee)
&& (d=2),\notag\\
\widehat{\phi_0^\ee}(\xi)
&=a_0\ee^{-1}\log(1/\ee)\chi^\ee(\xi)q(\xi),
& U_0&=\na\times\phi_0^\ee
&& (d=3).
\end{align}
{The velocity profile $U_0$ in \eqref{eq:intro-profiles}
   depends on $\ee$ through the potentials $\psi_0^\ee$ and $\phi_0^\ee$.
   We suppress this dependence in the notation for $U_0$.}
More generally, one may use any real, even, smooth vector field $q(\xi)$ that is
uniformly transverse to $\xi$ on the thin three-dimensional support.
The choice $q=e_3=(0,0,1)$ satisfies this condition for sufficiently small
$\ee$ and guarantees the lower bound below.
These profiles are real and divergence-free. For every fixed $m$,
\begin{align}\label{eq:intro-profile-sizes}
\|U_0\|_{\dot B^{d/2-1}_{2,1}}
&\le C a_0\log(1/\ee),\qquad \|U_0\|_{\dot B^{d/2-1}_{2,1}}\ge c a_0\log(1/\ee),\notag\\
\|U_0\|_{H^m}&\le C_m a_0\log(1/\ee),\notag\\
\|\widehat U_0\|_{L^1}
&\le C\ee^{(d-1)/2}a_0\log(1/\ee).
\end{align}
The first norm tends to infinity, whereas the last tends to zero.
The parameter $a_0>0$ is arbitrary and fixed; it does not tend to
zero with $\ee$.

The initial data and the solution are
decomposed as
\begin{equation}\label{eq:decomposition}
\begin{aligned}
u_0&=U_0+v_0,& F_0&=I+E_0+\tau_0=I+\tau_0,\\
u&=U+v,& F&=I+E+\tau,
\end{aligned}
\end{equation}
where $E_0=0$. Let $\PP=I-\na\Delta^{-1}\dv $ be the Leray projector
onto divergence-free vector fields, and set $\Lambda=(-\Delta)^{1/2}$.
We choose $(U,E)$ to solve the projected linear background system
\begin{equation}\label{eq:background}
\begin{cases}
\p_tU-\mu\Delta U=\eta\PP\dv E,\\
\p_tE=\na U,\\
\dv U=0,\qquad\dv E^\top=0,\\
(U,E)|_{t=0}=(U_0,0).
\end{cases}
\end{equation}
The Piola condition in \eqref{eq:background} implies
\begin{equation}\label{eq:pressure}
\dv \dv E
=\p_i\p_j E_{ij}=0,\qquad
\PP\dv E=\dv E.
\end{equation}
In particular, $E$ absorbs the large linear stretching source
$\na U$; it is not required to be small in its full critical Besov norm.
Because $E(0)=0$ and $\p_tE=\na U$, the rows of $E$ remain
curl-free. Define the background effective variable by
\begin{align*}
G:=\Lambda^{-1}\PP\dv E,\qquad G(0)=0.
\end{align*}
The row-gradient structure gives $E=-\Lambda^{-1}\na G$, and
\begin{equation}\label{eq:coupled-background-effective}
\begin{cases}
\p_tU+\mu\Lambda^2U=\eta\Lambda G,\\
\p_tG=-\Lambda U.
\end{cases}
\end{equation}
Eliminating $G$ gives
\begin{align*}
\p_{tt}U+\mu\Lambda^2\p_tU+\eta\Lambda^2U=0.
\end{align*}
This damped-wave coupling explains how velocity viscosity can
transfer dissipation to the deformation component.

Subtracting \eqref{eq:background} from \eqref{eq:model} gives the
perturbation system for $(v,\tau)$, which is displayed in
\eqref{eq:perturbation-system-proof}. Besides mixed terms, it contains
only the pure-background defects
\begin{equation}\label{eq:background-defects}
R_1:=-U\cdot\na U+\eta\dv (EE^\top),\qquad
R_2:=(\na U)E-U\cdot\na E .
\end{equation}
In particular, the equation for $\tau$ has no standalone $\na U$
term. Define the effective perturbation variable by
\begin{equation}\label{eq:intro-effective-perturbation-variable}
g:=\Lambda^{-1}\PP\dv \tau,\qquad
g(0)=\Lambda^{-1}\PP\dv \tau_0.
\end{equation}
The lowercase $g$ describes the perturbation $\tau$, whereas the
uppercase $G$ describes the background $E$; they are distinct fields.
They satisfy
$$
\Lambda^{-1}\PP\dv (F-I)=G+g.
$$
The variable $g$ inherits the same velocity--deformation coupling
as the background.

Define the Gronwall coefficient of the background by
\begin{equation}\label{eq:background-multiplier}
\mathcal A(t):=\theta_E(t)+\theta_E(t)^2,
\end{equation}
where $\theta_E(t)$ is the explicit multiplier coefficient of the
background $(U,E)$ given in \eqref{eq:mu-background-envelope}; it carries a
positive power of $\ee$ and decays exponentially in time. These are the only
quantities through which the background enters the Gronwall argument of
Section~\ref{sec:stability-proof}. In particular the large norm
$\|U(t)\|_{\dot B^{d/2+1}_{2,1}}$, whose time integral may be of order
$a_0\log(1/\ee)$, does not enter $\mathcal A$: by
Lemma~\ref{lem:annular-two-size} and Lemma~\ref{lem:annular-commutator},
every product and every commutator involving $U$ is controlled by
$\theta_E$. Proposition~\ref{prop:defect}, specifically
\eqref{eq:defect-integrated}, proves
$$
\|\mathcal A\|_{L^1(0,\infty)}
\le C\,\overline\theta_E\,(1+\overline\theta_E)\longrightarrow0
\quad(\ee\to0),\qquad
\overline\theta_E:=\sup_{t\ge0}\theta_E(t),
$$
for every fixed $a_0>0$.

The main result can now be stated.
\begin{thm}[A class of global solutions with large critical velocity]
\label{thm:large}
Let $d=2,3$ and fix $\mu,\eta>0$. There are positive
constants $C_1,C_3,c_*$ depending only on $d,\mu,\eta,\rho$,
the chosen polarization, and the
fixed annular and dyadic conventions; in particular they do not depend
on the amplitude. Let $a_0>0$ be arbitrary. There is $\ee_0>0$, depending on
$a_0$ and on the fixed parameters above, such that the following holds for
every $0<\ee\le\ee_0$. Let $(U,E)$ be
the background \eqref{eq:background} for \eqref{eq:intro-profiles}.
With $E_0=0$, take
\begin{align*}
u_0=U_0+v_0,\qquad F_0=I+E_0+\tau_0=I+\tau_0,
\end{align*}
where $U_0$ is the profile in \eqref{eq:intro-profiles}.
Let
$v_0\in\dot B^{d/2-1}_{2,1}$ and
$\tau_0\in\widetilde B^{d/2,\infty}_\rho$ satisfy
\begin{align*}
\dv v_0=0,\qquad
\dv F_0^\top=0,\qquad \det F_0=1,
\end{align*}
and the commuting-column compatibility \eqref{eq:commuting-columns}. Assume that
\begin{equation}\label{eq:intro-smallness}
\|v_0\|_{\dot B^{d/2-1}_{2,1}}
+\|\tau_0\|_{\widetilde B^{d/2,\infty}_\rho}\le c_*.
\end{equation}
Then \eqref{eq:model} has a global solution $(u,F)$ such that,
for every finite $T>0$,
\begin{equation}\label{eq:intro-solution-class}
\begin{aligned}
u&\in C([0,T];\dot B^{d/2-1}_{2,1}(\R^d))
\cap L^1(0,T;\dot B^{d/2+1}_{2,1}(\R^d)),\\
F-I&\in C([0,T];\dot B^{d/2}_{2,1}(\R^d)).
\end{aligned}
\end{equation}
The solution is unique among solutions with these regularities
and the same initial data. The pressure is determined up to
an additive function of time.
Writing $u=U+v$ and $F=I+E+\tau$, define
\begin{align*}
g(t):=\Lambda^{-1}\PP\dv \tau(t),
\qquad \tau(t)=F(t)-I-E(t).
\end{align*}
Then
\begin{align}\label{eq:intro-global-bound}
&\|v\|_{\widetilde L^\infty_T\dot B^{d/2-1}_{2,1}}
+\mu\|v\|_{L^1_T\dot B^{d/2+1}_{2,1}}
+\|\tau\|_{\widetilde L^\infty_T\widetilde B^{d/2,\infty}_\rho}
+\mu\|g\|_{L^1_T\widetilde B^{d/2,1}_\rho}\notag\\
&\quad\le C_1
\Big(\|v_0\|_{\dot B^{d/2-1}_{2,1}}
+\|\tau_0\|_{\widetilde B^{d/2,\infty}_\rho}
+C_3\ee^{(d-1)/2}a_0^2\log^2(1/\ee)\Big).
\end{align}
The constants are independent of $T$. Moreover,
\begin{equation}\label{eq:large-initial}
\|u_0\|_{\dot B^{d/2-1}_{2,1}}
\ge c\,a_0\log(1/\ee)-\|v_0\|_{\dot B^{d/2-1}_{2,1}} .
\end{equation}
Thus the admissible initial velocity norms are unbounded as
$\ee\to0$. No smallness of the full background Besov norms and no
smallness of the amplitude $a_0$ is required.
\end{thm}

\begin{remark}[Size of the admissible class]\label{rem:simple-condition}
The radius $c_*$ in \eqref{eq:intro-smallness} is independent of $\ee$
and of $a_0$. Thus the admissible perturbations fill a ball of fixed radius
in the critical space, around a profile whose critical norm and $L^2$ norm
are of order $a_0\log(1/\ee)$, with $a_0>0$ arbitrary. The reason is that
the exponential factor produced by Gronwall's lemma is bounded: its
exponent is at most $C\|\mathcal A\|_{L^1(0,\infty)}\le C$ for
$\ee\le\ee_0$; see Section~\ref{sec:stability-proof}.

The logarithmic amplitude is not essential. The proof uses the
profile only through its fixed annular support, the support-volume bound
$C\ee^{d-1}$ and its $L^2$ size. If $a_0\log(1/\ee)$ is replaced in
\eqref{eq:intro-profiles} by an amplitude $A_\ee>0$, the defect scale becomes
$\ee^{(d-1)/2}A_\ee^2$, and the coefficient $\theta_E$ in
\eqref{eq:mu-background-envelope} becomes $A_\ee$ times a positive power of
$\ee$ (and a logarithm if $d=2$). The same argument therefore applies, for
instance, to $A_\ee=a_0\ee^{-(d-1)/4}$ with $a_0$ sufficiently small, with
the right-hand side of \eqref{eq:intro-global-bound} replaced by
$C_1(\|v_0\|_{\dot B^{d/2-1}_{2,1}}
+\|\tau_0\|_{\widetilde B^{d/2,\infty}_\rho}+C_3\ee^{(d-1)/2}A_\ee^2)$. We do
not pursue this generalization here.
\end{remark}

The theorem concerns the specified Fourier-localized class and small
compatible perturbations of that class.
In particular $v_0=\tau_0=0$ gives $F_0=I$ and a
solenoidal $u_0=U_0$, so all compatibility conditions hold
and \eqref{eq:intro-smallness} is trivially satisfied.
Thus the class contains data with arbitrarily large critical velocity norm.
The forcing scale $\ee^{(d-1)/2}a_0^2\log^2(1/\ee)$ is obtained
from the pure-background defects and the compatibility defect.
It tends to zero as $\ee\to0$ for every fixed $a_0>0$, and no
exponentially large Gronwall factor multiplies it.

The diagonal orientation specifies the explicit profile. The stability
estimates use a fixed annulus away from the origin, the support-volume
bound $C\ee^{d-1}$, and the $L^2$ size of order $a_0\log(1/\ee)$.
The angular restriction applies to $U_0$. The small compatible
perturbations $v_0,\tau_0$ have arbitrary Fourier support.
Estimate \eqref{eq:intro-global-bound} quantifies stability relative
to the coupled background, with defect scale
$\ee^{(d-1)/2}a_0^2\log^2(1/\ee)$.

\subsection{\texorpdfstring{Comparison with known large-data results}{Comparison with known large-data results}}
\label{subsec:comparison}
We compare Theorem~\ref{thm:large} with the existing global results for
structured large data. In each case the data of Theorem~\ref{thm:large} do
not satisfy the hypotheses of the cited result.

Zhang and Fang \cite{ZhangFangLp} obtained global solutions for
highly oscillatory initial velocities. For a precise comparison, we
use Theorem~1.2 and (1.11)--(1.12) of the preprint
\cite{ZhangFangLpPreprint}. There $2\le p_1\le p_2<\infty$,
$1\le r\le\infty$, and $-1<s<d/2-1$, with the upper endpoint
also allowed for $r=1$. For $F_0=I$ their smallness condition reduces to
\[
 \|u_0\|_{\dot B^s_{2,r}}+
 \|u_0^h\|_{\dot B^{d/p_2-1}_{p_2,1}}\le\lambda,
 \qquad u_0^h=\sum_{2^j>R_0}\dot\Delta_j u_0 .
\]
Only the second term is restricted to high frequencies. For $u_0=U_0$
and $p_2>2$, interpolation and the finite number of active blocks give
\[
\|U_0^h\|_{\dot B^{d/p_2-1}_{p_2,1}}
\lesssim\|U_0\|_{L^2}^{2/p_2}\|\widehat U_0\|_{L^1}^{1-2/p_2}
\lesssim a_0\log(1/\ee)\,\ee^{(d-1)(1-2/p_2)/2}.
\]
For each fixed admissible $s,r$, the first term satisfies
\begin{align*}
c_{s,r}a_0\log(1/\ee)&\le\|U_0\|_{\dot B^s_{2,r}}\le C_{s,r}a_0\log(1/\ee),\\
c a_0\log(1/\ee)&\le\|U_0\|_{L^2}\le C a_0\log(1/\ee)
\longrightarrow\infty .
\end{align*}
Thus no choice of $R_0$ restores this particular smallness condition.
The comparison concerns the full velocity term in (1.12) of
\cite{ZhangFangLpPreprint}. A criterion measuring only the low modes
in $L^2$ would require a separate analysis.

Fang, Zhang and Zi \cite{FangZhangZiDispersive}
use dispersion to allow large low-frequency velocities. In the
present family the annulus is fixed as $\ee$ decreases, and its
support volume shrinks.

{Wang, Xin, Yang and Yuan \cite{WangXinYangYuan}
allow large velocity oscillations under a smallness assumption on
the initial kinetic energy. For the unperturbed data considered here,
the fixed annulus and \eqref{eq:intro-profile-sizes} give
$\|u_0\|_{L^2}=\|U_0\|_{L^2}\ge c a_0\log(1/\ee)\to\infty$.
Thus the large size of these data is already visible in $L^2$.}

Zhu's Theorem~1.1 \cite{ZhuCone} imposes a cone condition on the
full initial pair and assumes smallness of the aperture times its
$H^2$ size. The cone is stated using the angle to a fixed oriented
vector. A real-valued profile has reflection-symmetric Fourier
support, so its two opposite portions cannot both lie in
a single cone of aperture strictly less than $\pi/2$.
Products between these portions can generate arbitrarily low output
frequencies, which the defect and multiplier estimates must control.

Finally, the Fourier-localization construction of \cite{DaiTanWu} for
an Oldroyd--B-type model relies on a zero stress background and on direct
dissipation in the stress equation. Neither is available for
\eqref{eq:model}, where the stretching source $\na U$ forces a large
deformation background; see also the corresponding remark in
Section~\ref{sec:frequency-profiles}.

{The conclusion concerns the critical solution class
\eqref{eq:intro-solution-class}. No uniform bound on higher Sobolev
norms is asserted.}

\subsection{\texorpdfstring{Organization of the paper}{Organization of the paper}}
The proof combines the geometric compatibility identities with
a frequency-dependent energy estimate and a localized multiplier
argument. Section~\ref{sec:preparation} introduces the hybrid norms,
the compatibility defect, and the basic Hodge estimate.

Section~\ref{sec:frequency-profiles} constructs the profiles in
dimensions two and three, computes their support volumes, and
estimates the background and compatibility defects. In particular,
their divergence structure supplies the extra low-frequency factor
needed to sum the defects in dimension two. Section~\ref{sec:background-proof}
proves the spectral decay and critical-norm lower bounds for the coupled
linear background. Section~\ref{sec:analytic-tools} establishes the product,
commutator, annular multiplier, annular commutator, and localized Hodge estimates
needed for the large-background class; they are applied in
Section~\ref{sec:stability-proof}.

Section~\ref{sec:stability-proof} derives the perturbation system and
{bounds the sources directly and estimates the source
terms of the derivative cross-energy identity in integral form.}
Both effective equations retain
the same projected transport, so their transport cross terms
cancel. A derivative cross energy controls the additional
high-frequency deformation derivative, while a separate velocity
estimate recovers the full parabolic dissipation.

Finally, Section~\ref{sec:localized-closure} uses the critical local
theory of \cite{ZhangFang} and the finite-time continuation argument
to prove Theorem~\ref{thm:large}.

\section{Preparation}\label{sec:preparation}

We use the unitary Fourier transform and homogeneous blocks
$\dot\Delta_j$ with the low-frequency normalization
$\dot S_j f\to0$ in $\mathcal S'$ as $j\to-\infty$ for the perturbation
fields. Write $f_j=\dot\Delta_j f$ for a frequency block. For
$1\le p\le\infty$ we use
\[
\|f\|_{\widetilde L^p_T\dot B^s_{2,1}}
=\sum_j2^{js}\|f_j\|_{L^p(0,T;L^2)}.
\]
For hybrid spaces the same convention applies with the weights in
\eqref{eq:hybrid-besov}. For $p=1$ this equals the ordinary time
integral by Tonelli's theorem.

\begin{definition}[Hybrid Besov norms]
For $\rho>0$, $s\in\R$, and $q\in\{1,\infty\}$, set
\beq\label{eq:hybrid-besov}
\|f\|_{\widetilde B^{s,q}_{\rho}}
:=\sum_{j\in\Z}2^{js}
\max\Big\{\rho,2^{-j}\Big\}^{1-2/q}
\big\|\dot\Delta_jf\big\|_{L^2}.
\eeq
\end{definition}
Here $\widetilde B^{s,\infty}_{\rho}$ measures one less derivative at
low frequencies and $s$ derivatives at high frequencies, whereas
$\widetilde B^{s,1}_{\rho}$ is the corresponding dissipative space.
For fixed $\rho$, one has
\begin{align*}
\widetilde B^{s,\infty}_{\rho}\sim
\dot B^{s-1}_{2,1}\cap\dot B^s_{2,1},
\qquad
\widetilde B^{s,1}_{\rho}\sim
\dot B^{s+1}_{2,1}+\dot B^s_{2,1}.
\end{align*}
With the usual low--high frequency interpretation, the notation
$\widetilde B^{s,\infty}_{\rho}$ and $\widetilde B^{s,1}_{\rho}$ follows the hybrid
Besov-space notation used in the literature; see Danchin
\cite{DanchinLowMach}.

Thus the critical perturbation spaces are
\begin{align*}
\dot B^{d/2-1}_{2,1}(\R^d)\times
\widetilde B^{d/2,\infty}_{\rho}(\R^d).
\end{align*}
In the present paper, the Lebesgue exponent
$p=2$ and the dyadic summation index $1$ are fixed and therefore
suppressed in the notation. Hybrid Besov spaces have also been used
for Oldroyd-type and incompressible viscoelastic models; see Zi
\cite{ZiOldroyd}, Bae and Shin \cite{BaeShinOldroyd}, and Zhao and Wu
\cite{ZhaoWuOldroyd}. These spaces are standard in the critical theory
of partially dissipative viscoelastic systems; see
\cite{ZhangFang,CrinBaratDanchin,DanchinSurvey}.

The pure-background compatibility defect is
\beq\label{eq:curl-background-defect}
\mathcal Q^E_{ijk}
:=E_{\ell j}\p_\ell E_{ik}
-E_{\ell k}\p_\ell E_{ij},
\eeq
where repeated indices are summed.

\begin{lemma}[Elementary hybrid embeddings]
\label{lem:hybrid-interpolation}
For fixed $\rho>0$ and homogeneous low-frequency normalization,
\begin{equation}\label{eq:hybrid-interpolation}
\|f\|_{\dot B^{d/2}_{2,1}}^2
\le C_\rho
\|f\|_{\widetilde B^{d/2,\infty}_{\rho}}
\|f\|_{\widetilde B^{d/2,1}_{\rho}}.
\end{equation}
Moreover, the following two embeddings hold:
\begin{align}\label{eq:hybrid-one-sided-embeddings}
\|f\|_{\dot B^{d/2}_{2,1}}
\le C_\rho\|f\|_{\widetilde B^{d/2,\infty}_{\rho}},
\qquad
\|f\|_{\widetilde B^{d/2,1}_{\rho}}
\le C_\rho\|f\|_{\dot B^{d/2}_{2,1}}.
\end{align}
\end{lemma}
\begin{proof}
By definition \eqref{eq:hybrid-besov}, the dyadic weights of
$\widetilde B^{d/2,\infty}_{\rho}$ and
$\widetilde B^{d/2,1}_{\rho}$ are respectively
\begin{align*}
2^{jd/2}\max\big\{\rho,2^{-j}\big\},
\qquad
\frac{2^{jd/2}}{\max\big\{\rho,2^{-j}\big\}}.
\end{align*}
Their geometric mean is exactly $2^{jd/2}$. Hence Cauchy--Schwarz
in the dyadic sum gives
\begin{align*}
\|f\|_{\dot B^{d/2}_{2,1}}^2
&=\left(\sum_j2^{jd/2}\|\dot\Delta_jf\|_{L^2}\right)^2\\
&\le
\left(\sum_j2^{jd/2}\max\big\{\rho,2^{-j}\big\}\|\dot\Delta_jf\|_{L^2}\right)
\left(\sum_j\frac{2^{jd/2}}{\max\big\{\rho,2^{-j}\big\}}
\|\dot\Delta_jf\|_{L^2}\right)\\
&=\|f\|_{\widetilde B^{d/2,\infty}_{\rho}}
\|f\|_{\widetilde B^{d/2,1}_{\rho}}.
\end{align*}
Since
$\max\big\{\rho,2^{-j}\big\}\ge\min\big\{1,\rho\big\}$ and $\max\{\rho,2^{-j}\}^{-1}\le\max\big\{1,\rho^{-1}\big\}$,
$$
2^{jd/2}\le\frac{1}{\min\big\{1,\rho\big\}}\,2^{jd/2}\max\big\{\rho,2^{-j}\big\},
\qquad
\frac{2^{jd/2}}{\max\big\{\rho,2^{-j}\big\}}
\le\max\big\{1,\rho^{-1}\big\}\,2^{jd/2}.
$$
Summation over $j$ gives the two displayed embeddings.
\end{proof}

\begin{lemma}[Row-wise Hodge reconstruction]
\label{lem:hodge-background}
Let the rows of $E$ be curl-free, let
$\dv E^\top=\dv \tau^\top=0$, and suppose
\begin{align}\label{eq:tau-curl-compatibility}
\p_k\tau_{ij}-\p_j\tau_{ik}
=\,&\mathcal Q^E_{ijk}
+E_{\ell j}\p_\ell\tau_{ik}
-E_{\ell k}\p_\ell\tau_{ij}\notag\\
&+\tau_{\ell j}\p_\ell E_{ik}
-\tau_{\ell k}\p_\ell E_{ij}
+\tau_{\ell j}\p_\ell\tau_{ik}
-\tau_{\ell k}\p_\ell\tau_{ij}.
\end{align}
Set
\begin{equation}\label{eq:g-tau-definition}
g:=\Lambda^{-1}\PP\dv \tau,\qquad
Q:=\Lambda^{-1}\mathcal Q^E .
\end{equation}
(The field $Q$ is not needed in this lemma; it enters
Lemma~\ref{lem:localized-hodge-before}.)
For every dyadic index $j$,
\[
\|\dot\Delta_j\tau\|_{L^2}\le C\left(\|\dot\Delta_j g\|_{L^2}+
\|\dot\Delta_j\Lambda^{-1}\curl \tau\|_{L^2}\right).
\]
Moreover, the curl has the divergence representation
\eqref{eq:curl-div-form} below. Both conclusions hold without
any smallness condition.
\end{lemma}
\begin{proof}
We use the row-wise curl convention
\begin{align*}
(\curl \tau)_{ijk}
=\p_k\tau_{ij}-\p_j\tau_{ik}.
\end{align*}
First, Piola gives \(\sum_i\p_i\tau_{ij}=0\) for every \(j\).
Commuting derivatives, we obtain
\begin{align*}
\dv \dv \tau
=\sum_{i,j}\p_i\p_j\tau_{ij}
=\sum_j\p_j\Bigl(\sum_i\p_i\tau_{ij}\Bigr)=0.
\end{align*}
Consequently \(\PP\dv \tau=\dv \tau\),
and the definition of \(g\) implies
\(\sum_k\p_k\tau_{ik}=\Lambda g_i\).
For each component, direct differentiation gives
\begin{align*}
\sum_k\p_k(\curl \tau)_{ijk}
&=\Delta\tau_{ij}-\p_j\sum_k\p_k\tau_{ik},\\
\tau_{ij}
&=-\Lambda^{-2}\p_j\Lambda g_i
  -\sum_k\Lambda^{-2}\p_k
                 (\curl \tau)_{ijk}.
\end{align*}
The second identity holds on each homogeneous dyadic block.
Both operators acting on \(g\) and on
\(\Lambda^{-1}\curl \tau\) are of order zero.
In particular, Plancherel's theorem yields
\begin{align*}
\|\dot\Delta_j\tau\|_{L^2}
\le C\Bigl(\|\dot\Delta_j g\|_{L^2}
+\|\dot\Delta_j\Lambda^{-1}\curl \tau\|_{L^2}\Bigr).
\end{align*}
Next, write out the divergence structure of the compatibility terms.
The two Piola conditions imply
\(\p_\ell E_{\ell j}=\p_\ell\tau_{\ell j}=0\),
where \(\ell\) is summed. Thus, for example,
\begin{align*}
\p_\ell(E_{\ell j}\tau_{ik})
=(\p_\ell E_{\ell j})\tau_{ik}
+E_{\ell j}\p_\ell\tau_{ik}
=E_{\ell j}\p_\ell\tau_{ik}.
\end{align*}
Applying the same product rule to all six terms in
\eqref{eq:tau-curl-compatibility} gives the exact identity
\begin{align}\label{eq:curl-div-form}
(\curl \tau)_{ijk}
={}&\mathcal Q^E_{ijk}
+\p_\ell(E_{\ell j}\tau_{ik}-E_{\ell k}\tau_{ij})\notag\\
&+\p_\ell(\tau_{\ell j}E_{ik}-\tau_{\ell k}E_{ij})
+\p_\ell(\tau_{\ell j}\tau_{ik}-\tau_{\ell k}\tau_{ij}).
\end{align}
Multiplying the block estimate by either weight in
\eqref{eq:hybrid-besov} and summing yields the corresponding hybrid
estimate. The same argument applies after taking a time supremum on
each block.
\end{proof}

\begin{prop}[Large coupled backgrounds based on Fourier localization]\label{prop:linear-background}
	Let $d=2$ or $3$. Let $U_0$ be the velocity profile constructed by Fourier
localization in Section~\ref{sec:frequency-profiles}. Set $G_0=0$ and $E_0=0$, and let $(U,G)$ solve
	\beq\label{eq:Ug}
	\begin{cases}
		\p_tU-\mu\Dd U=\eta\Lambda G,\\
		\p_tG=-\Lambda U,\\
		\dv U=\dv G=0,\\
		(U,G)|_{t=0}=(U_0,0).
	\end{cases}
	\eeq
Define
\beq\label{eq:E-g}
	E=-\Lambda^{-1}\na G.
\eeq
Then $(U,E)$ solves \eqref{eq:background}. Its Fourier support remains localized away from the origin and, for every fixed $m\ge0$, there are constants {$C_m>0$} and $\gamma_0>0$, independent of $\ee$, such that
\beq\label{eq:linear-decay}
	\|U(t)\|_{H^m}+\|E(t)\|_{H^m}
	\le C_m e^{-\gamma_0 t}\|U_0\|_{H^m}.
\eeq
Moreover,
\begin{align}\label{eq:large-critical}
\|U_0\|_{\dot B^{1/2}_{2,1}(\R^3)}&\ge {c} a_0\log(1/\ee),
		&&d=3,\notag\\
\|U_0\|_{\dot B^0_{2,1}(\R^2)}&\ge {c} a_0\log(1/\ee),
		&&d=2.
\end{align}
\end{prop}
\begin{remark}
The proof of Proposition~\ref{prop:linear-background} is given in Section~\ref{sec:background-proof}. It analyzes
the Fourier-mode system for $(U,G)$, proves uniform exponential decay
on the fixed annulus, reconstructs $E$ from $G$, and establishes the
large critical Besov lower bound for the initial velocity.

This proposition supplies the explicit linear background used in
Theorem~\ref{thm:large}. It does not by itself prove global existence;
the nonlinear background defects are estimated separately in
Proposition~\ref{prop:defect}, and the perturbation estimate is proved in
Section~\ref{sec:stability-proof}; global continuation is summarized
later in Section~\ref{sec:localized-closure}.

\end{remark}

\section{Velocity profiles based on Fourier localization}\label{sec:frequency-profiles}

Fix a constant $a_0>0$. The number $a_0$ is the fixed amplitude
parameter of the spectrally localized profile; it is independent of $\ee$. It controls
the size of the initial velocity and is not required to be small;
recall that $a_0\log(1/\ee)\to\infty$ as $\ee\to0$. In this section the dependence
of $U_0$, $U$, $E$, $G$, $R_1$, and $R_2$ on $\ee$ is understood and is
therefore suppressed from the notation. {For \(d=3\)
we use the outer region \(\mathcal D_3\) from
Section~\ref{sec:introduction}.} For the lower-volume bound, we use its
smaller subset
\begin{align*}
\mathcal D_{3,1}=\Big\{\xi\in\R^3:
|\xi_i-\xi_j|\le\frac{\ee}{2},
\frac{5}{4}\le|\xi|^2\le\frac{7}{4},
1\le i<j\le3\Big\}.
\end{align*}
\par\medskip\noindent\textbf{Geometry and volume of the three-dimensional support.}\enspace
We give the computation behind the thin diagonal localization.
{For $\xi\in\R^3$, put $r=\xi_1+\xi_2+\xi_3$ and let
$x=(r/3,r/3,r/3)$ be its orthogonal projection onto the diagonal.
Then
\begin{align*}
|\xi-x|^2
&=\sum_{i=1}^3(\xi_i-r/3)^2\\
&=|\xi|^2-\frac{2r}{3}(\xi_1+\xi_2+\xi_3)+\frac{r^2}{3}\\
&=|\xi|^2-\frac{r^2}{3},
\end{align*}
and
\begin{align*}
\sum_{1\le i<j\le3}(\xi_i-\xi_j)^2
&=2|\xi|^2-2(\xi_1\xi_2+\xi_1\xi_3+\xi_2\xi_3)\\
&=3|\xi|^2-(\xi_1+\xi_2+\xi_3)^2
=3|\xi-x|^2.
\end{align*}
Consequently, $|\xi-x|\le\ee/\sqrt3$ implies
$|\xi_i-\xi_j|\le\ee$ for all $i<j$.
Conversely, $\xi\in\mathcal D_3$ implies $|\xi-x|\le\ee$.}

To make the volume estimates explicit, let
$n=(1,1,1)/\sqrt3$. Every $\xi\in\R^3$ has the unique orthogonal
decomposition
\begin{align*}
\xi=tn+z,\qquad
t=\xi\cdot n=\frac{\xi_1+\xi_2+\xi_3}{\sqrt3},
\qquad z\perp n.
\end{align*}
This is a change of coordinates, not an additional assumption on
$\xi$. With $r=\xi_1+\xi_2+\xi_3$, one has
\begin{align*}
tn=\left(\frac r3,\frac r3,\frac r3\right)=x,
\qquad z=\xi-x.
\end{align*}
Thus $t$ measures position along the diagonal and $z$ is the
two-dimensional transverse component. The identity above shows that
the conditions $|\xi_i-\xi_j|\le\ee$ constrain precisely this
transverse component to $|z|=O(\ee)$, while
$1\le|\xi|^2=t^2+|z|^2\le2$ restricts $t$ to a pair of intervals of total length
$O(1)$. Consequently, the volume scale is
$O(1)\times O(\ee^2)=O(\ee^2)$.

The orthogonal change of coordinates $(t,z)\mapsto\xi$ has Jacobian
one. More explicitly, the outer set is contained in
$\{|t|\le\sqrt2,\ |z|\le\ee\}$, so
$|\mathcal D_3|\le2\sqrt2\pi\ee^2$.
For $0<\ee\le1$, the cylinder
\begin{align*}
\sqrt{4/3}\le t\le\sqrt{3/2},\qquad |z|\le\ee/4,\qquad z\perp n
\end{align*}
is contained in $\mathcal D_{3,1}$: indeed,
\begin{align*}
|\xi_i-\xi_j|\le\sqrt2|z|\le\ee/2,\qquad
\frac54\le\frac43\le|\xi|^2=t^2+|z|^2
\le\frac32+\frac1{16}<\frac74.
\end{align*}
Its volume is
$(\sqrt{3/2}-\sqrt{4/3})\pi\ee^2/16$. Hence
\begin{align*}
c\ee^2\le|\mathcal D_{3,1}|
\le|\mathcal D_3|\le C\ee^2.
\end{align*}
Choose a real even smooth cutoff $\chi^\ee$ supported in
$\mathcal D_3$ and equal to one on $\mathcal D_{3,1}$.
Let $q(\xi)$ be a real, even, smooth polarization, with its derivatives
uniformly bounded on the fixed annulus, and assume
\begin{align*}
\inf_{\xi\in\mathcal D_3}|\xi\times q(\xi)|\ge c_q>0.
\end{align*}
For example, one may take the constant polarization $q(\xi)=e_3$:
because $\mathcal D_3$ is concentrated near the diagonal
direction $(1,1,1)$, this transversality condition holds for all
sufficiently small $\ee$. {Use this cutoff and
polarization in the three-dimensional profile \eqref{eq:intro-profiles}.}
The divergence-free condition follows from
\begin{align*}
\dv U_0
=\dv (\na\times\phi_0^\ee)=0.
\end{align*}
In Fourier variables,
\begin{align*}
\widehat U_0(\xi)
=i\xi\times\widehat{\phi_0^\ee}(\xi)
=i a_0\ee^{-1}\log(1/\ee)
\chi^\ee(\xi)\,\xi\times q(\xi).
\end{align*}
By the transverse polarization condition,
\begin{align*}
|\xi\times q(\xi)|\ge c_q>0
\qquad\text{on }\mathcal D_3.
\end{align*}
Since $\chi^\ee=1$ on $\mathcal D_{3,1}$, Plancherel's theorem
and $|\mathcal D_{3,1}|\ge c\ee^2$ imply
\begin{align*}
\|U_0\|_{L^2(\R^3)}^2
&=\int_{\R^3}|\widehat U_0(\xi)|^2\,d\xi\\
&\ge c_q^2a_0^2\ee^{-2}\log^2(1/\ee)
\int_{\mathcal D_{3,1}}d\xi\\
&\ge c a_0^2\log^2(1/\ee).
\end{align*}
The Fourier support is contained in the fixed annulus
$1\le|\xi|^2\le2$. Thus only finitely many homogeneous
Littlewood--Paley blocks contribute, uniformly in $\ee$, and
\begin{equation}\label{eq:profile-large-3d}
\|U_0\|_{\dot B^{1/2}_{2,1}(\R^3)}
\ge c\|U_0\|_{L^2(\R^3)}
\ge c a_0\log(1/\ee).
\end{equation}

For $d=2$, use the already defined outer region $\mathcal D_2$.
For the lower-volume bound, consider its smaller subset
\begin{align*}
\mathcal D_{2,1}=\Big\{\xi\in\R^2:
|\xi_1-\xi_2|\le\ee/2,
\frac{5}{4}\le|\xi|^2\le\frac{7}{4}\Big\}.
\end{align*}
\par\medskip\noindent\textbf{Two-dimensional support.}\enspace
With $n=(1,1)/\sqrt2$ and $m=(1,-1)/\sqrt2$, write $\xi=tn+zm$.
Then
\begin{align*}
|\xi|^2=t^2+z^2,\qquad \xi_1-\xi_2=\sqrt2z,\qquad d\xi=dt\,dz.
\end{align*}
Thus $\mathcal D_2\subset
\{|t|\le\sqrt2,\ |z|\le\ee/\sqrt2\}$ and
$|\mathcal D_2|\le4\ee$.
For $0<\ee\le1$, the rectangle
\begin{align*}
\sqrt{4/3}\le t\le\sqrt{3/2},\qquad |z|\le\ee/(2\sqrt2)
\end{align*}
is contained in $\mathcal D_{2,1}$, since its squared radius lies
between $4/3$ and $3/2+1/8<7/4$. Therefore
\begin{align*}
c\ee\le|\mathcal D_{2,1}|
\le|\mathcal D_2|\le C\ee.
\end{align*}
Choose a real even smooth cutoff $\chi_1^\ee$ supported in
$\mathcal D_2$ and equal to one on $\mathcal D_{2,1}$.
{Use this cutoff in the two-dimensional profile
\eqref{eq:intro-profiles}. Its parity gives a real-valued velocity.}
The divergence-free condition follows directly from the stream
function representation:
\begin{align*}
\dv U_0
=\p_1\p_2\psi_0^\ee
-\p_2\p_1\psi_0^\ee=0.
\end{align*}
{Taking the Fourier transform of the stream-function
representation in \eqref{eq:intro-profiles} gives}
\begin{align*}
\widehat U_0(\xi)
=i(\xi_2,-\xi_1)\widehat{\psi_0^\ee}(\xi),
\qquad
|\widehat U_0(\xi)|^2
=|\xi|^2|\widehat{\psi_0^\ee}(\xi)|^2.
\end{align*}
Since $\chi_1^\ee=1$ on $\mathcal D_{2,1}$ and
$|\xi|^2\ge5/4$ there, Plancherel's theorem yields
\begin{align*}
\|U_0\|_{L^2(\R^2)}^2
&=\int_{\R^2}|\xi|^2
\big|\widehat{\psi_0^\ee}(\xi)\big|^2\,d\xi\\
&\ge \frac54 a_0^2\ee^{-1}\log^2(1/\ee)
\int_{\mathcal D_{2,1}}d\xi\\
&\ge c a_0^2\log^2(1/\ee),
\end{align*}
where the last inequality uses
$|\mathcal D_{2,1}|\ge c\ee$.
The Fourier support is contained in the fixed annulus
$1\le|\xi|^2\le2$. Hence only finitely many homogeneous
Littlewood--Paley blocks contribute, with constants independent of
$\ee$, and
\begin{equation}\label{eq:profile-large-2d}
\|U_0\|_{\dot B^0_{2,1}(\R^2)}
\ge c\|U_0\|_{L^2(\R^2)}
\ge c a_0\log(1/\ee).
\end{equation}

\begin{remark}[Relation with the large-data construction of Dai--Tan--Wu]
The Fourier localization used here is related to the large-data
construction in \cite{DaiTanWu}, but the role of the present
construction is more specific. We include the geometric calculation
because the proof of Theorem~\ref{thm:large} requires the precise
volume bounds
\begin{align*}
|\mathcal D_d|\sim\ee^{d-1},
\qquad
\|U_0\|_{\dot B^{d/2-1}_{2,1}}
\gtrsim a_0\log(1/\ee),
\end{align*}
as well as a polarization that is uniformly transverse on the
support. These estimates produce the factor
$\ee^{(d-1)/2}$ in the background multiplier and defect bounds.

{The construction in \cite{DaiTanWu} uses \(\gamma=0\) (in the notation of that paper),
a zero stress background and direct dissipation in the stress
equation. Here the stretching source \(\na U\) generates the
deformation background \(E\) through the coupled system
\eqref{eq:background}. Velocity dissipation controls the effective
deformation, and the Piola and curl identities recover the bounds
on \(\tau\) required for \eqref{eq:intro-global-bound}.}
\end{remark}

\subsection{Proof of Proposition \ref{prop:linear-background}}
\label{sec:background-proof}
\label{prop:linear-proof}

\begin{proof}
On each Fourier mode, $(\widehat U,\widehat G)$ solves
\[
\frac{d}{dt}\begin{pmatrix}\widehat U\\ \widehat G\end{pmatrix}
=\begin{pmatrix}-\mu|\xi|^2&\eta|\xi|\\- |\xi|&0\end{pmatrix}
\begin{pmatrix}\widehat U\\ \widehat G\end{pmatrix}.
\]
Eliminating $\widehat G$ yields
\[
\p_{tt}\widehat U+\mu|\xi|^2\p_t\widehat U+\eta|\xi|^2\widehat U=0,
\]
The characteristic roots are
\beq\label{eq:roots}
\lambda_\pm(|\xi|)=\frac{-\mu|\xi|^2\pm\sqrt{\mu^2|\xi|^4-4\eta|\xi|^2}}{2}.
\eeq
The initial support lies in
$\mathcal D_d\subset\{1\le|\xi|\le\sqrt2\}$ and the system does not couple distinct frequencies. Thus the support of $(U,G)$ stays in this fixed annulus; take $r_0=1$ and $r_1=\sqrt2$ below.

If the discriminant is nonnegative, then
\[
\lambda_+(|\xi|)=-\frac{2\eta|\xi|^2}{\mu|\xi|^2+\sqrt{\mu^2|\xi|^4-4\eta|\xi|^2}}
\le-\frac{\eta r_0^2}{\mu r_1^2},
\]
and $\lambda_-\le\lambda_+$. If it is negative, then
$\operatorname{Re}\lambda_\pm=-\mu|\xi|^2/2\le-\mu r_0^2/2$. Consequently, with
$b=\min\{\mu r_0^2/2,\eta r_0^2/(\mu r_1^2)\}>0$,
$\operatorname{Re}\lambda_\pm\le-b$ uniformly on the annulus.

Let $M(|\xi|)$ denote the matrix in the mode equation. Cayley--Hamilton, including at a repeated root, gives
\[
e^{tM}=e^{t\lambda_-}I+(M-\lambda_-I)\int_0^t e^{(t-s)\lambda_++s\lambda_-}\,ds.
\]
Indeed, at a double root the integral is $te^{t\lambda_-}$ and $(M-\lambda_-I)^2=0$. Since $M-\lambda_-I$ is uniformly bounded on the fixed annulus,
$\|e^{tM}\|\le(1+Kt)e^{-bt}\le C e^{-bt/2}$, with constants depending only on $\mu,\eta,r_0,r_1$. In particular,
\beq\label{eq:mode-decay}
|\widehat U(t,\xi)|+|\widehat G(t,\xi)|\le Ce^{-ct}|\widehat U_0(\xi)|.
\eeq

Integrating the mode estimate after multiplication by $(1+|\xi|^2)^{m/2}$ gives
$\|U(t)\|_{H^m}+\|G(t)\|_{H^m}\le Ce^{-ct}\|U_0\|_{H^m}$ (after adjusting $C,c$). Since $E=-\Lambda^{-1}\nabla G$ and the corresponding multiplier has modulus one, the same bound holds for $E$. Moreover, \eqref{eq:E-g} and $\dv G=0$ imply
\[
\p_tE=\nabla U,\qquad \dv E=\Lambda G,\qquad \dv E^\top=0,
\]
so the background system and its initial conditions are satisfied. Finally, the profile estimates \eqref{eq:profile-large-3d} and \eqref{eq:profile-large-2d} give \eqref{eq:large-critical}. This proves the proposition.
\end{proof}

\subsection{\texorpdfstring{Background and defect estimates}{Background and defect estimates}}
\label{subsec:defect-estimates}

For the background constructed above, collect its defects as
\begin{align}\label{eq:A-R}
\mathcal R(t):=\,\|R_1(t)\|_{\dot B^{d/2-1}_{2,1}}
+\|R_2(t)\|_{\widetilde B^{d/2,\infty}_{\rho}}
+\|\Lambda^{-1}\mathcal Q^E(t)\|_{
\widetilde B^{d/2,\infty}_{\rho}}
+\|\Lambda^{-1}\mathcal Q^E(t)\|_{
\widetilde B^{d/2,1}_{\rho}},
\end{align}
where $R_1$ and $R_2$ are the defects defined in
\eqref{eq:background-defects}.

\begin{prop}[Detailed background and defect estimates]
\label{prop:defect}
Let $d=2,3$, and let $(U,E)$ be the coupled linear background
associated with the Fourier-localized profile of amplitude $a_0$.
For every fixed integer $m\ge0$,
\begin{align*}
\big|\supp \widehat U_0\big|\le C\ee^{d-1},
\qquad
\|U_0\|_{H^m}\le C_m a_0\log(1/\ee).
\end{align*}
There exist constants $c,C>0$, independent of $\ee$, such that
\begin{align}\label{eq:background-small-multiplier}
\|\widehat U(t)\|_{L^1}+\|\widehat E(t)\|_{L^1}
&\le C\ee^{(d-1)/2}a_0\log(1/\ee)e^{-ct},\\
\mathcal R(t)
&\le C\ee^{(d-1)/2}a_0^2\log^2(1/\ee)e^{-2ct}.
\label{eq:RB-pointwise}
\end{align}
Consequently, for all sufficiently small $\ee$,
\begin{align}\label{eq:defect-integrated}
\|\mathcal R\|_{L^1(0,\infty)}+
\sup_{t\ge0}\|\Lambda^{-1}\mathcal Q^E(t)\|_{\widetilde B^{d/2,\infty}_{\rho}}
&\le C\ee^{(d-1)/2}a_0^2\log^2(1/\ee),\notag\\
\|\mathcal A\|_{L^1(0,\infty)}
&\le C\,\overline\theta_E\,(1+\overline\theta_E),
\qquad\overline\theta_E:=\sup_{t\ge0}\theta_E(t),
\end{align}
where $\mathcal A=\theta_E+\theta_E^2$ is the coefficient
\eqref{eq:background-multiplier} and $\theta_E$ is given by
\eqref{eq:mu-background-envelope}. In particular, for every fixed $a_0>0$,
both left-hand sides in \eqref{eq:defect-integrated} tend to zero as
$\ee\to0$.
\end{prop}

\begin{proof}
By Proposition~\ref{prop:linear-background}, the Fourier supports of
$U(t)$ and $E(t)$ remain in the fixed annulus containing
$\supp \widehat U_0$, and \eqref{eq:linear-decay} gives
\begin{align*}
\|U(t)\|_{H^m}+\|E(t)\|_{H^m}
\le C_m e^{-\gamma_0t}\|U_0\|_{H^m}.
\end{align*}
Since $U(t)$ and $E(t)$ have Fourier support in $\mathcal D_d$, Fourier inversion, Cauchy--Schwarz, and the linear decay estimate give
\begin{align*}
\|\widehat U(t)\|_{L^1}+\|\widehat E(t)\|_{L^1}
&\le C|\mathcal D_d|^{1/2}
\bigl(\|U(t)\|_{L^2}+\|E(t)\|_{L^2}\bigr)\\
&\le C\ee^{(d-1)/2}a_0\log(1/\ee)e^{-ct}.
\end{align*}
By Fourier inversion, the same upper bound holds for
$\|U(t)\|_{L^\infty}+\|E(t)\|_{L^\infty}$.
We next estimate the three defects. The incompressibility condition
$\dv U=0$ and the Piola condition $\dv E^\top=0$ yield the
divergence representations
\begin{align*}
R_1&=-\dv (U\otimes U)
+\eta\dv (EE^\top),\\
(R_2)_{ij}
&=\p_k\big(U_iE_{kj}-U_kE_{ij}\big),\\
\mathcal Q^E_{ijk}
&=\p_\ell
\big(E_{\ell j}E_{ik}-E_{\ell k}E_{ij}\big).
\end{align*}
For dyadic blocks with $j\le0$, the divergence representations give
\begin{align*}
\|\dot\Delta_jR_1\|_{L^2}
&\le C2^j(\|U\otimes U\|_{L^2}+\|EE^\top\|_{L^2}),\\
\|\dot\Delta_jR_2\|_{L^2}&\le C2^j\|U\otimes E\|_{L^2}.
\end{align*}
For the compatibility defect, the estimate
$\|\dot\Delta_j\Lambda^{-1}\mathcal Q^E\|_{L^2}
\le C2^{jd/2}\|E\|_{L^2}^2$ alone would lose the required small
factor $\ee^{(d-1)/2}$. We use the additional row-gradient structure.
In this calculation only, put $W=-\Lambda^{-1}G$, so that
$E_{ij}=\p_jW_i$. Commuting the derivatives gives
\begin{align*}
E_{\ell j}E_{ik}-E_{\ell k}E_{ij}
&=(\p_jW_\ell)(\p_kW_i)
  -(\p_kW_\ell)(\p_jW_i)\\
&=\p_j(W_\ell\p_kW_i)
  -\p_k(W_\ell\p_jW_i),\\
\mathcal Q^E_{ijk}
&=\p_\ell\p_j(W_\ell E_{ik})
  -\p_\ell\p_k(W_\ell E_{ij}).
\end{align*}
On a dyadic annulus, $\Lambda^{-1}\p_\ell\p_j$
has $L^2$ operator norm at most $C2^j$. Consequently,
\begin{align*}
\|\dot\Delta_j\Lambda^{-1}\mathcal Q^E\|_{L^2}
&\le C2^j\|W\otimes E\|_{L^2}\\
&\le C2^j\|W\|_{L^\infty}\|E\|_{L^2}\\
&\le C2^j\ee^{(d-1)/2}a_0^2\log^2(1/\ee)e^{-2ct}.
\end{align*}
The last line follows directly by Fourier inversion: $W$ has the
same annular support as $G$, $|\xi|^{-1}$ is bounded there, and hence
\begin{align*}
\|W(t)\|_{L^\infty}
\le C|\supp \widehat U_0|^{1/2}\|G(t)\|_{L^2}
\le C\ee^{(d-1)/2}a_0\log(1/\ee)e^{-ct}.
\end{align*}
For fixed $\rho$, and all sufficiently negative $j$, the hybrid
weights are $2^{j(d/2-1)}$ and $2^{j(d/2+1)}$, respectively.
After multiplication by the extra $2^j$, their low-frequency sums
are bounded by the convergent series
\begin{align*}
\sum_{j\le j_\rho}2^{jd/2}<\infty,\qquad
\sum_{j\le j_\rho}2^{j(d/2+2)}<\infty,
\end{align*}
where $j_\rho\le0$ is fixed so that $2^{-j_\rho}\ge\rho$.
For $R_1$, the corresponding series is
$\sum_{j\le j_\rho}2^{jd/2}
$.
The finitely many remaining blocks up to frequency one cause no
difficulty. This argument retains the small support-volume factor
also in dimension two.
For $j>0$, only finitely many blocks occur, because all products have
Fourier support in a fixed ball. Using
\begin{align*}
\|fg\|_{L^2}\le\|f\|_{L^\infty}\|g\|_{L^2}
\end{align*}
together with \eqref{eq:linear-decay} and
\eqref{eq:background-small-multiplier}, and then summing the low and
high blocks with the weights in
$\dot B^{d/2-1}_{2,1}$ and
$\widetilde B^{d/2,\infty}_{\rho}$, gives
\begin{align*}
&\|R_1(t)\|_{\dot B^{d/2-1}_{2,1}}
+\|R_2(t)\|_{\widetilde B^{d/2,\infty}_{\rho}}
+\|\Lambda^{-1}\mathcal Q^E(t)\|_{
\widetilde B^{d/2,\infty}_{\rho}}
+\|\Lambda^{-1}\mathcal Q^E(t)\|_{
\widetilde B^{d/2,1}_{\rho}}\\
&\qquad\le
C\ee^{(d-1)/2}\|U_0\|_{H^{2}}^2e^{-2ct}\\
&\qquad\le
C\ee^{(d-1)/2}a_0^2\log^2(1/\ee)e^{-2ct}.
\end{align*}
The use of the divergence representations at low frequencies is
essential in dimension two; it avoids the false implication
$L^2\hookrightarrow\dot B^0_{2,1}$. This proves
\eqref{eq:RB-pointwise}. Integration in time gives
\eqref{eq:defect-integrated}.
For its $\mathcal A$ bound, recall from \eqref{eq:mu-background-envelope}
that $\theta_E(t)=\overline\theta_E\,e^{-ct}$, a formula which uses only
\eqref{eq:linear-decay} and the support-volume bound. Hence
\[
\int_0^\infty\bigl\{\theta_E(t)+\theta_E(t)^2\bigr\}\,dt
=\frac{\overline\theta_E}{c}+\frac{\overline\theta_E^{\,2}}{2c}.
\]
Finally $\overline\theta_E\to0$ and
$\ee^{(d-1)/2}a_0^2\log^2(1/\ee)\to0$ as $\ee\to0$, for every fixed
$a_0>0$.
\end{proof}

\section{Analytic tools}\label{sec:analytic-tools}

\subsection{\texorpdfstring{\textcolor{black}{Product and commutator estimates for the perturbation}}{Product and commutator estimates for the perturbation}}
Let $(\dot\Delta_j)_{j\in\Z}$ be a homogeneous Littlewood--Paley
decomposition on $\R^d$, and let
$\dot S_j=\sum_{k<j}\dot\Delta_k$. We use the usual homogeneous Besov
and Chemin--Lerner norms. On the support of $\dot\Delta_j$,
\begin{align*}
\|\Lambda^\sigma\dot\Delta_jf\|_{L^2}
\sim2^{j\sigma}\|\dot\Delta_jf\|_{L^2},
\qquad \sigma\in\R.
\end{align*}
The product, commutator, transport, and hybrid Besov estimates below
are standard; see
\cite{BCD,CheminMasmoudi,ZhangFang,CrinBaratDanchin,DanchinSurvey}.
They are stated here in the precise form used in the proof.

\begingroup\color{black}
For related product and transport estimates see \cite[Section~3]{ZhangFang} and \cite{DanchinFourier}. We include the dyadic proof for the indices used below.
\par\endgroup

\begin{lemma}[Critical product and commutator estimates]
\label{lem:product-detailed}
Let $d=2,3$. Then
\begin{align}
\|fg\|_{\dot B^{d/2-1}_{2,1}}
&\le C\|f\|_{\dot B^{d/2}_{2,1}}
\|g\|_{\dot B^{d/2-1}_{2,1}},
\label{eq:product-sd}\\
\|fg\|_{\dot B^{d/2}_{2,1}}
&\le C\|f\|_{\dot B^{d/2}_{2,1}}
\|g\|_{\dot B^{d/2}_{2,1}},
\label{eq:product-rd}\\
\|fg\|_{\widetilde B^{d/2,\infty}_{\rho}}
&\le C\|f\|_{\dot B^{d/2}_{2,1}}
\|g\|_{\widetilde B^{d/2,\infty}_{\rho}}.
\label{eq:product-hybrid}
\end{align}
If $a$ is divergence-free and
$s\in(-d/2,d/2+1]$, then there exists a nonnegative sequence
$(c_j)_{j\in\Z}$ with $\sum_jc_j=1$ such that
\begin{align}\label{eq:commutator-standard}
\|[\dot\Delta_j,a\cdot\na]f\|_{L^2}
\le Cc_j2^{-js}
\|\na a\|_{\dot B^{d/2}_{2,1}}
\|f\|_{\dot B^s_{2,1}}.
\end{align}
The energy-hybrid commutator estimate follows by treating the two
indices $d/2-1$ and $d/2$ separately. The estimate is used only in
the energy-hybrid space required below.
\end{lemma}

\begin{proof}
We prove the two ordinary product estimates together, with
$\sigma\in\{d/2-1,d/2\}$. Bony's decomposition is
\begin{align*}
fg=\dot T_fg+\dot T_gf+\dot R(f,g),\qquad
\dot T_fg=\sum_k\dot S_{k-1}f\,\dot\Delta_k g,\qquad
\dot R(f,g)=\sum_{|k-\ell|\le1}\dot\Delta_k f\,\dot\Delta_\ell g.
\end{align*}
For the paraproducts, an output block $\dot\Delta_j$ can be nonzero
only when $|j-k|\le N_0$, for a fixed integer $N_0$ depending on
the dyadic partition. For the remainder, the output need not stay
away from zero; the restriction is only $j\le k+N_0$.

\smallskip\noindent\textit{Low frequencies of \(f\), high frequencies of \(g\).}
Bernstein's inequality gives
\begin{align*}
\|\dot S_{k-1}f\|_{L^\infty}
\le C\sum_{\ell<k-1}2^{\ell d/2}\|\dot\Delta_\ell f\|_{L^2}
\le C\|f\|_{\dot B^{d/2}_{2,1}}.
\end{align*}
Bound each product in $L^2$ and sum over the finitely many output
indices $j$ for each $k$. Then
\begin{align*}
\|\dot T_fg\|_{\dot B^\sigma_{2,1}}
\le C\sum_k2^{k\sigma}\|\dot S_{k-1}f\|_{L^\infty}
                       \|\dot\Delta_k g\|_{L^2}
\le C\|f\|_{\dot B^{d/2}_{2,1}}\|g\|_{\dot B^\sigma_{2,1}}.
\end{align*}

\smallskip\noindent\textit{High frequencies of \(f\), low frequencies of \(g\).}
Here the low-frequency factor must be estimated using only the
$\dot B^\sigma_{2,1}$ norm of $g$. Since $d/2-\sigma\ge0$,
\begin{align*}
\|\dot S_{k-1}g\|_{L^\infty}
&\le C\sum_{\ell<k-1}2^{\ell(d/2-\sigma)}
                         2^{\ell\sigma}\|\dot\Delta_\ell g\|_{L^2}\\
&\le C2^{k(d/2-\sigma)}\|g\|_{\dot B^\sigma_{2,1}} .
\end{align*}
Thus
\begin{align*}
\|\dot T_gf\|_{\dot B^\sigma_{2,1}}
&\le C\sum_k2^{k\sigma}\|\dot S_{k-1}g\|_{L^\infty}
                         \|\dot\Delta_k f\|_{L^2}\\
&\le C\|g\|_{\dot B^\sigma_{2,1}}
       \sum_k2^{kd/2}\|\dot\Delta_k f\|_{L^2} .
\end{align*}
In particular, when $\sigma=d/2-1$, the factor $2^k$ from
$\dot S_{k-1}g$ falls on the high-frequency factor $f$.

\smallskip\noindent\textit{Comparable input frequencies.}
For $|k-\ell|\le1$, use the $L^1\to L^2$ bound for the
output block (its convolution kernel has $L^2$ norm bounded by
$C2^{jd/2}$) and H\"older's inequality:
\begin{align*}
\|\dot\Delta_j(\dot\Delta_k f\,\dot\Delta_\ell g)\|_{L^2}
\le C2^{jd/2}\|\dot\Delta_k f\|_{L^2}\|\dot\Delta_\ell g\|_{L^2} .
\end{align*}
Since $\sigma+d/2>0$, the sum over $j\le k+N_0$ satisfies
$\sum_{j\le k+N_0}2^{j(\sigma+d/2)}\le C2^{k(\sigma+d/2)}$.
Consequently, using $2^{k\sigma}\sim2^{\ell\sigma}$ for neighboring
inputs,
\begin{align*}
\|\dot R(f,g)\|_{\dot B^\sigma_{2,1}}
&\le C\sum_{|k-\ell|\le1}
 \bigl(2^{kd/2}\|\dot\Delta_k f\|_{L^2}\bigr)
 \bigl(2^{\ell\sigma}\|\dot\Delta_\ell g\|_{L^2}\bigr)\\
&\le C\|f\|_{\dot B^{d/2}_{2,1}}\|g\|_{\dot B^\sigma_{2,1}}.
\end{align*}
In dimension two at $\sigma=0$, the output weight in this sum is
$2^j$, not $1$, so arbitrarily low output frequencies are summable.
Combining the three bounds proves \eqref{eq:product-sd} and
\eqref{eq:product-rd}. Applying them at both indices in the
energy hybrid norm proves \eqref{eq:product-hybrid}, since its
weight is
$2^{jd/2}\max\{\rho,2^{-j}\}
={\max\{\rho 2^{jd/2},2^{j(d/2-1)}\}}$.

The dyadic commutator estimate \eqref{eq:commutator-standard} is
the standard transport estimate; see \cite{BCD,ZhangFang}.
Summing it separately at $s=d/2-1$ and $s=d/2$, with the second
sum multiplied by {$\rho$}, gives its energy hybrid version.
\end{proof}

\begin{lemma}[Multiplier commutator estimates]
\label{lem:multiplier-commutator}
Let $M(D)$ have a smooth symbol away from the origin, homogeneous of
degree $m$, and let $d=2,3$. For divergence-free $u$, the cases
$(m,\sigma)=(0,d/2-1),(0,d/2),(1,d/2)$
satisfy
\begin{equation}\label{eq:multiplier-commutator}
\big\|[u\cdot\na,M(D)]f\big\|_{\dot B^{\sigma-m}_{2,1}}
\le C\|\na u\|_{\dot B^{d/2}_{2,1}}\|f\|_{\dot B^\sigma_{2,1}}.
\end{equation}
The constant depends only on $d$, the dyadic decomposition, and
finitely many derivatives of the symbol restricted to the unit sphere.
\end{lemma}

\begin{proof}
In the interaction between
$\dot S_{k-1}u$ and $f_k=\dot\Delta_k f$, localize the symbol
to an annulus containing the high input and the product output.
The resulting kernel $K_k$ satisfies
$\||x|K_k\|_{L^1}\le C2^{k(m-1)}$ by scaling and smoothness.
The difference $\dot S_{k-1}u(x)-\dot S_{k-1}u(y)$ in the
commutator kernel and Bernstein's bound on $\na f_k$ give
\begin{align*}
C2^{km}\|\na\dot S_{k-1}u\|_{L^\infty}\|f_k\|_{L^2}
\end{align*}
as an \(L^2\) bound. Sum the neighboring output blocks with weight
\(2^{j(\sigma-m)}\) and use
\(\|\na\dot S_{k-1}u\|_{L^\infty}\le C\|\na u\|_{\dot B^{d/2}_{2,1}}\).

For high \(u_k=\dot\Delta_k u\) and low \(f\), Bernstein gives
\begin{align*}
\|\na M(D)\dot S_{k-1}f\|_{L^\infty}
&\le C2^{k(1+m+d/2-\sigma)}\|f\|_{\dot B^\sigma_{2,1}},\\
\|\na\dot S_{k-1}f\|_{L^\infty}
&\le C2^{k(1+d/2-\sigma)}\|f\|_{\dot B^\sigma_{2,1}} .
\end{align*}
In the second commutator term \(M(D)\) acts on the product and costs
\(2^{km}\) on its annular output. Both terms therefore sum with
weight \(2^{k(1+d/2)}\|u_k\|_{L^2}\) after including the output weight.

For comparable inputs \(u_k,f_\ell\), \(|k-\ell|\le1\),
use \(\dv u_k=0\) to put the derivative on the output
in both products, componentwise. For \(j\le k+C_0\), H\"older and
the \(L^1\)-to-\(L^2\) kernel estimate give
\begin{align*}
\|\dot\Delta_j[u_k\cdot\na,M(D)]f_\ell\|_{L^2}
\le C2^{j(1+d/2)}(2^{\ell m}+2^{jm})\|u_k\|_{L^2}\|f_\ell\|_{L^2} .
\end{align*}
Since \(m\ge0\), the factor in parentheses is at most \(C2^{km}\).
The weighted sum in \(j\) converges because
\(1+d/2+\sigma-m>0\). Its bound is
\(C2^{k(1+d/2)}\|u_k\|_{L^2}\,2^{\ell\sigma}\|f_\ell\|_{L^2}\).
Summation over comparable inputs completes the proof, including
the zero output index in dimension two. Taking
\(M(D)=\Lambda^{-1}\PP\dv \) and combining the two
degree-zero cases gives the energy hybrid estimate; taking
\(M(D)=\Lambda\) gives the estimate at output index \(d/2-1\).
\end{proof}

\begin{lemma}[Hybrid product estimates]
\label{lem:localized-multiplier}
For $d=2,3$, the following hold whenever the displayed norms are finite:
\begin{align}\label{eq:localized-multiplier}
\|fh\|_{\widetilde B^{d/2,\infty}_{\rho}}&\le C\|f\|_{\dot B^{d/2}_{2,1}}\|h\|_{\widetilde B^{d/2,\infty}_{\rho}}
\le C_\rho\|f\|_{\widetilde B^{d/2,\infty}_{\rho}}\|h\|_{\widetilde B^{d/2,\infty}_{\rho}},\\
\|fh\|_{\widetilde B^{d/2,1}_{\rho}}&\le C_\rho\big\{
\|f\|_{\widetilde B^{d/2,\infty}_{\rho}}\|h\|_{\widetilde B^{d/2,1}_{\rho}}+\|f\|_{\widetilde B^{d/2,1}_{\rho}}\|h\|_{\widetilde B^{d/2,\infty}_{\rho}}\big\},
\label{eq:symmetric-D-product}\\
\|\dv (fh)\|_{\dot B^{d/2-1}_{2,1}}
&\le C\|f\|_{\dot B^{d/2}_{2,1}}\|h\|_{\dot B^{d/2}_{2,1}}.
\label{eq:div-product-correct}
\end{align}
\end{lemma}

\begin{proof}
The first inequality in \eqref{eq:localized-multiplier} is
\eqref{eq:product-hybrid}, and the second follows from the embedding
\eqref{eq:hybrid-one-sided-embeddings}.
For the second, the algebra property at $d/2$ and the elementary embedding lemma above give
\begin{align*}
\|fh\|_{\widetilde B^{d/2,1}_{\rho}}&\le C_\rho\|fh\|_{\dot B^{d/2}_{2,1}}
\le C_\rho\|f\|_{\dot B^{d/2}_{2,1}}\|h\|_{\dot B^{d/2}_{2,1}}\\
&\le C_\rho
\sqrt{\|f\|_{\widetilde B^{d/2,\infty}_{\rho}}\|f\|_{\widetilde B^{d/2,1}_{\rho}}\|h\|_{\widetilde B^{d/2,\infty}_{\rho}}\|h\|_{\widetilde B^{d/2,1}_{\rho}}}\\
&\le C_\rho\big\{\|f\|_{\widetilde B^{d/2,\infty}_{\rho}}\|h\|_{\widetilde B^{d/2,1}_{\rho}}
+\|f\|_{\widetilde B^{d/2,1}_{\rho}}\|h\|_{\widetilde B^{d/2,\infty}_{\rho}}\big\}.
\end{align*}
Finally $\dv $ lowers regularity by one, proving \eqref{eq:div-product-correct}.
\end{proof}

\begin{remark}[Small backgrounds]
For comparison, suppose that $\|E\|_{\widetilde B^{d/2,\infty}_\rho}
+\|\tau\|_{\widetilde B^{d/2,\infty}_\rho}$ is sufficiently small.
Applying Lemma~\ref{lem:localized-multiplier} to the products in
\eqref{eq:curl-div-form} and using the boundedness of
$\Lambda^{-1}\p_\ell$ gives, after absorption,
\begin{align*}
\|\tau\|_{\widetilde B^{d/2,\infty}_\rho}
&\lesssim\|g\|_{\widetilde B^{d/2,\infty}_\rho}+\|Q\|_{\widetilde B^{d/2,\infty}_\rho},\\
\|\tau\|_{\widetilde B^{d/2,1}_\rho}
&\lesssim\|g\|_{\widetilde B^{d/2,1}_\rho}+\|Q\|_{\widetilde B^{d/2,1}_\rho}
+\|E\|_{\widetilde B^{d/2,1}_\rho}\|\tau\|_{\widetilde B^{d/2,\infty}_\rho}.
\end{align*}
Indeed, the coefficient of the unknown norm in each estimate is at
most $C_\rho(\|E\|_{\widetilde B^{d/2,\infty}_\rho}
+\|\tau\|_{\widetilde B^{d/2,\infty}_\rho})$. For the profiles of
Theorem~\ref{thm:large}, Section~\ref{sec:stability-proof} instead uses
Lemma~\ref{lem:localized-hodge-before}, which allows a large background
in the energy norm.
\end{remark}

\subsection{\texorpdfstring{\textcolor{black}{Products and commutators with annular backgrounds}}{Products and commutators with annular backgrounds}}
\label{subsec:annular-multipliers}
Let $A$ be a scalar or matrix field with Fourier support in
{$\{\kappa_-\le|\xi|\le\kappa_+\}$}. Define
\begin{align}\label{eq:localized-mu}
\theta_2[A]&=\|\widehat A\|_{L^1}
\left\{1+\log_+\frac{\|A\|_{L^2}}{\|\widehat A\|_{L^1}}\right\},
\notag\\
\theta_3[A]&=\|\widehat A\|_{L^1}
+\|\widehat A\|_{L^1}^{2/3}\|A\|_{L^2}^{1/3}.
\end{align}
Here $\log_+z=\max\{0,\log z\}$ and $\theta_d[0]=0$.
In the estimates below, $\theta=\theta_d[A]$, so
$\|\widehat A\|_{L^1}\le\theta$.
The small Fourier norm follows from the measure of the Fourier support.

\begin{lemma}[Annular multiplication with low-frequency inputs]
\label{lem:annular-two-size}
With $\widetilde B^{d/2,\infty}_{\rho},\widetilde B^{d/2,1}_{\rho}$ defined above, the following hold:
\begin{align}
\|Af\|_{\widetilde B^{d/2,\infty}_{\rho}}&\le C\theta\,\|f\|_{\widetilde B^{d/2,\infty}_{\rho}},\label{eq:annular-H}\\
\|Af\|_{\widetilde B^{d/2,1}_{\rho}}&\le C\big\{\|\widehat A\|_{L^1}\|f\|_{\widetilde B^{d/2,1}_{\rho}}+\theta\|f\|_{\widetilde B^{d/2,\infty}_{\rho}}\big\},
\label{eq:annular-D}\\
\|A\na v\|_{\widetilde B^{d/2,\infty}_{\rho}}&\le C\big\{\|\widehat A\|_{L^1}\|v\|_{\dot B^{d/2+1}_{2,1}}
+\theta\|v\|_{\dot B^{d/2}_{2,1}}\big\},
\label{eq:annular-stretch}\\
\|v\cdot\na A\|_{\widetilde B^{d/2,\infty}_{\rho}}&\le C\big\{\|\widehat A\|_{L^1}\|v\|_{\dot B^{d/2}_{2,1}}
+\theta\|v\|_{\dot B^{d/2-1}_{2,1}}\big\}.
\label{eq:annular-advection}
\end{align}
If $A$ is a matrix field and the products have the corresponding
matrix dimensions, then
\begin{align}
\|\dv (Af)\|_{\dot B^{d/2-1}_{2,1}}
+\|\dv (fA)\|_{\dot B^{d/2-1}_{2,1}}
\le C\theta\,\|f\|_{\widetilde B^{d/2,\infty}_{\rho}}.
\label{eq:annular-divergence}
\end{align}
The constants are independent of $\|A\|_{L^2}$; $\|A\|_{L^2}$ occurs only through $\theta$.
\end{lemma}

\begin{proof}
{Choose fixed integers $k_-<k_+$ so that a block $f_k$ with
$k\le k_-$ has frequency much smaller than both $\kappa_-$ and
$\rho^{-1}$, while a block with $k\ge k_+$ has frequency much larger
than both $\kappa_+$ and $\rho^{-1}$.
The middle input range contains finitely many blocks. Constants
depending on these fixed thresholds are harmless.}

\par\medskip\noindent\textbf{Low input, annular output.}\enspace
For $k\le k_-$ the product $Af_k$ has output in a fixed annulus,
and therefore only finitely many nonzero output blocks. Moreover,
\begin{equation}\label{eq:two-bound-low-input}
\|Af_k\|_{L^2}
\le C\min\Big\{\|\widehat A\|_{L^1},\|A\|_{L^2}2^{kd/2}\Big\}\|f_k\|_{L^2}.
\end{equation}
The first bound uses $\|A\|_{L^\infty}\le C\|\widehat A\|_{L^1}$ and the second uses
$\|f_k\|_{L^\infty}\le C2^{kd/2}\|f_k\|_{L^2}$.
Relative to the low-frequency $\widetilde B^{d/2,\infty}_{\rho}$ weight
$2^{k(d/2-1)}$, the coefficient is
\begin{align*}
m_k=\min\Big\{\|\widehat A\|_{L^1}2^{-k(d/2-1)},\|A\|_{L^2}2^k\Big\}.
\end{align*}
If $d=2$, then $m_k\le \|\widehat A\|_{L^1}$.
If $d=3$, writing $x=2^k$,
\begin{align*}
\min\Big\{\|\widehat A\|_{L^1}x^{-1/2},\|A\|_{L^2}x\Big\}\le \|\widehat A\|_{L^1}^{2/3}\|A\|_{L^2}^{1/3}.
\end{align*}
This proves the low-input part of both \eqref{eq:annular-H}
and the $\theta\|f\|_{\widetilde B^{d/2,\infty}_{\rho}}$ term in \eqref{eq:annular-D}.
For \eqref{eq:annular-stretch}, the derivative on $v_k$
inserts $2^k$. Relative to the weight $2^{kd/2}$ this produces
the same $m_k$, proving its low-input bound.
For \eqref{eq:annular-advection}, fixed-annulus differentiation
of $A$ replaces $\|\widehat A\|_{L^1},\|A\|_{L^2}$ by at most fixed multiples of $\|\widehat A\|_{L^1},\|A\|_{L^2}$.

\par\medskip\noindent\textbf{Middle input, possibly arbitrarily low output.}\enspace
For $k_-<k<k_+$, there are infinitely many possible low output
blocks, so no finite-neighbor argument is permitted. Instead,
Young's convolution inequality and the $L^1$ Bernstein estimate give
\begin{equation}\label{eq:two-bound-low-output}
\|\dot\Delta_j(Af_k)\|_{L^2}
\le C\min\Big\{\|\widehat A\|_{L^1},\|A\|_{L^2}2^{jd/2}\Big\}\|f_k\|_{L^2} .
\end{equation}
Indeed $\|Af_k\|_{L^1}\le \|A\|_{L^2}\|f_k\|_{L^2}$.
In dimension three, the low $\widetilde B^{d/2,\infty}_{\rho}$ sum is bounded by
$C\|\widehat A\|_{L^1}\sum_{j\le J}2^{j/2}\le C\|\widehat A\|_{L^1}$, for fixed $J$.
In dimension two, split the sum at $2^j\sim \|\widehat A\|_{L^1}/\|A\|_{L^2}$ to obtain
\begin{align*}
\sum_{j\le J}\min\Big\{\|\widehat A\|_{L^1},\|A\|_{L^2}2^j\Big\}
\le C \|\widehat A\|_{L^1}\Big\{1+\log_+\big(\|A\|_{L^2}/\|\widehat A\|_{L^1}\big)\Big\}.
\end{align*}
This is the source of the logarithm in $\theta_2$.
The low $\widetilde B^{d/2,1}_{\rho}$ weight is $2^{j(d/2+1)}$; its sum is bounded
by $C\|\widehat A\|_{L^1}$ in either dimension. The input weights in the middle range
are comparable to constants. These observations prove all four
middle-input estimates, also when a derivative is present.

\par\medskip\noindent\textbf{High input, comparable high output.}\enspace
For $k\ge k_+$, the output frequency is comparable to $2^k$.
Using $\|Af_k\|_{L^2}\le C\|\widehat A\|_{L^1}\|f_k\|_{L^2}$ and summing the finitely
overlapping output annuli proves the high-input portions.
A derivative on $v_k$ costs $2^k$, whereas a derivative on the
fixed-annular background costs only a fixed constant.
{Finally, applying \eqref{eq:annular-H} componentwise and using
$\|\dv (Af)\|_{\dot B^{d/2-1}_{2,1}}
\le C\|Af\|_{\dot B^{d/2}_{2,1}}
\le C_\rho\|Af\|_{\widetilde B^{d/2,\infty}_\rho}$
gives \eqref{eq:annular-divergence} for both orders of multiplication.}
\end{proof}

\begin{remark}[Time-uniform form]
The block proof also gives
\begin{align*}
\|Af\|_{\widetilde L^\infty_T\widetilde B^{d/2,\infty}_{\rho}}
\le C\theta_{d,T}[A]\,
\|f\|_{\widetilde L^\infty_T\widetilde B^{d/2,\infty}_{\rho}},
\end{align*}
where
\begin{align*}
\theta_{2,T}[A]&=\|\widehat A\|_{L^\infty(0,T;L^1)}
\left(1+\log_+
\frac{\|A\|_{L^\infty(0,T;L^2)}}
{\|\widehat A\|_{L^\infty(0,T;L^1)}}\right),\\
\theta_{3,T}[A]&=\|\widehat A\|_{L^\infty(0,T;L^1)}
+\|\widehat A\|_{L^\infty(0,T;L^1)}^{2/3}
\|A\|_{L^\infty(0,T;L^2)}^{1/3}.
\end{align*}
Set $\theta_{d,T}[A]=0$ if $A=0$.
Take the time supremum of each input block before summing the output
blocks, and use the two uniform background bounds in the preceding proof.
\end{remark}

The velocity background $U$ has the same two Fourier sizes as $E$. The
next lemma shows that every commutator with $U\cdot\na$ occurring in
Section~\ref{sec:stability-proof} is controlled by $\|\widehat U\|_{L^1}$
alone, and the advection term $v\cdot\na U$ by $\theta_d[U]$. The standard
estimates \eqref{eq:product-sd}, \eqref{eq:commutator-standard} and
\eqref{eq:multiplier-commutator} would instead involve the large norm
$\|\na U\|_{\dot B^{d/2}_{2,1}}$.

\begingroup\color{black}
In particular, Lemma~\ref{lem:multiplier-commutator} will be applied to the perturbation $v$, whereas the following lemma will be applied to the annular velocity $U$.
\par\endgroup

\begin{lemma}[Annular advection and commutator estimates]
\label{lem:annular-commutator}
Let $d=2,3$, and let $W$ be a divergence-free vector field with Fourier
support in $\{\kappa_-\le|\xi|\le\kappa_+\}$. The following estimates hold
whenever their right-hand sides are finite; $W\cdot\na$ acts componentwise.
\begin{enumerate}[label=\textup{(\roman*)},leftmargin=*]
\item For every divergence-free vector field $f$,
\begin{equation}\label{eq:annular-adv-low}
\|f\cdot\na W\|_{\dot B^{d/2-1}_{2,1}}
\le C\,\theta_d[W]\,\|f\|_{\dot B^{d/2-1}_{2,1}} .
\end{equation}
\item For every $f$,
\begin{equation}\label{eq:annular-transport-comm}
\sum_{j\in\Z}2^{j(d/2-1)}\big\|[\dot\Delta_j,W\cdot\na]f\big\|_{L^2}
\le C\,\|\widehat W\|_{L^1}\,\|f\|_{\dot B^{d/2-1}_{2,1}} .
\end{equation}
\item Let $M_0(D)$ have a symbol that is smooth away from the origin and
homogeneous of degree zero. Then
\begin{align}
\big\|[W\cdot\na,M_0(D)]f\big\|_{\widetilde B^{d/2,\infty}_{\rho}}
&\le C\,\|\widehat W\|_{L^1}\,\|f\|_{\widetilde B^{d/2,\infty}_{\rho}},
\label{eq:annular-mult-comm}\\
\big\|[W\cdot\na,\Lambda]f\big\|_{\dot B^{d/2-1}_{2,1}}
&\le C\,\|\widehat W\|_{L^1}\,\|f\|_{\widetilde B^{d/2,\infty}_{\rho}} .
\label{eq:annular-Lambda-comm}
\end{align}
\end{enumerate}
The constants depend only on $d$, $\rho$, $\kappa_\pm$, the dyadic
decomposition, and finitely many derivatives of the symbol of $M_0$ on the
unit sphere. In \textup{(ii)} and \textup{(iii)} the norm $\|W\|_{L^2}$ does
not occur at all; in \textup{(i)} it occurs only through $\theta_d[W]$.
\end{lemma}

\begin{proof}
\emph{Notation and thresholds.} Write $f_k=\dot\Delta_kf$. Let
$\dot\Delta_j$ be the convolution with
$\varphi_j=2^{jd}\varphi_0(2^j\cdot)$, $\varphi_0\in\mathcal S$, and let the
spectrum of $f_k$ be contained in $\{c_12^k\le|\xi|\le c_22^k\}$. Fix
integers $k_-<k_+$, depending only on $\kappa_\pm$, $\rho$ and the dyadic
decomposition, such that
\[
c_22^{k_-}\le\tfrac12\kappa_-,\qquad 2^{-k_-}\ge\max\{1,\rho\},\qquad
c_12^{k_+}\ge2\kappa_+,\qquad 2^{-k_+}\le\rho .
\]
Denote by $w_j:=2^{jd/2}\max\{\rho,2^{-j}\}$ the weight of
$\widetilde B^{d/2,\infty}_{\rho}$. Then
\[
w_j=2^{j(d/2-1)}\ \ (j\le k_-),\qquad
w_j=\rho\,2^{jd/2}\ \ (j\ge k_+),\qquad
w_j\le C_J2^{j(d/2-1)}\ \ (j\le J)
\]
for every fixed $J$. Since $\widehat W$ is supported in the annulus,
\begin{equation}\label{eq:W-sizes}
\|W\|_{L^\infty}+\|\na W\|_{L^\infty}\le C\|\widehat W\|_{L^1},
\qquad \|\na W\|_{L^2}\le\kappa_+\|W\|_{L^2}.
\end{equation}
We decompose $f=\sum_kf_k$ and treat high, low and middle input indices $k$
separately. In each case we prove the four estimates for a single block
$f_k$, with the factor $2^{k(d/2-1)}\|f_k\|_{L^2}$ on the right of
\eqref{eq:annular-adv-low}--\eqref{eq:annular-transport-comm} and
$w_k\|f_k\|_{L^2}$ on the right of
\eqref{eq:annular-mult-comm}--\eqref{eq:annular-Lambda-comm}. Summation over
$k$ then proves the lemma. In \textup{(iii)} we write $M(D)$ for either
$M_0(D)$ or $\Lambda$, and $m\in\{0,1\}$ for its degree.

\emph{A kernel bound.} Let $T$ be the convolution with a kernel $K$ such
that $|z|\,\na K\in L^1$. Since $\dv W=0$, an integration by parts in $y$
gives
\[
[T,W\cdot\na]g(x)
=\int K(x-y)\bigl(W(y)-W(x)\bigr)\cdot\na g(y)\,dy
=\int\na K(x-y)\cdot\bigl(W(y)-W(x)\bigr)g(y)\,dy .
\]
By $|W(y)-W(x)|\le\|\na W\|_{L^\infty}|x-y|$ and Young's inequality,
\begin{equation}\label{eq:kernel-commutator}
\big\|[T,W\cdot\na]g\big\|_{L^2}
\le\|\na W\|_{L^\infty}\,\big\||z|\,\na K\big\|_{L^1}\,\|g\|_{L^2} .
\end{equation}

\emph{High input: $k\ge k_+$.} Every frequency $\eta$ of $f_k$
satisfies $|\eta|\ge2\kappa_+$. Hence all products of $W$, or of a
derivative of $W$, with $f_k$, with a derivative of $f_k$, or with
$M(D)f_k$, have spectrum in
$\{|\eta|/2\le|\xi|\le3|\eta|/2\}\subset2^k\mathcal C'$, where
$\mathcal C'=\{c_1/2\le|\xi|\le3c_2/2\}$. Consequently there is a fixed
$N_0$ such that $\dot\Delta_j$ of such a product vanishes unless
$|j-k|\le N_0$; the weights $2^{j(d/2-1)}$ and $w_j$ are then comparable to
$2^{k(d/2-1)}$ and $w_k$.

For \textup{(ii)}, the commutator $[\dot\Delta_j,W\cdot\na]f_k$ vanishes
unless $|j-k|\le N_0$. By \eqref{eq:kernel-commutator} with $K=\varphi_j$,
for which $\||z|\na\varphi_j\|_{L^1}=\||z|\na\varphi_0\|_{L^1}$, and by
\eqref{eq:W-sizes},
\begin{align*}
\big\|[\dot\Delta_j,W\cdot\na]f_k\big\|_{L^2}
&\le C\|\widehat W\|_{L^1}\|f_k\|_{L^2},\\
\sum_j2^{j(d/2-1)}\big\|[\dot\Delta_j,W\cdot\na]f_k\big\|_{L^2}
&\le C\|\widehat W\|_{L^1}2^{k(d/2-1)}\|f_k\|_{L^2} .
\end{align*}
For \textup{(iii)}, choose a smooth function $\widetilde\varphi$ supported in
an annulus and equal to one on $\mathcal C'\cup\{c_1\le|\xi|\le c_2\}$, and
put $M_k:=M(D)\widetilde\varphi(2^{-k}D)$. Then $M(D)f_k=M_kf_k$ and
$M(D)(W\cdot\na f_k)=M_k(W\cdot\na f_k)$, so that
$[W\cdot\na,M(D)]f_k=-[M_k,W\cdot\na]f_k$. The kernel of $M_k$ is
$2^{k(d+m)}K_0(2^k\cdot)$ with $K_0\in\mathcal S$, and
\eqref{eq:kernel-commutator} gives
\[
\big\|[W\cdot\na,M(D)]f_k\big\|_{L^2}\le C2^{km}\|\widehat W\|_{L^1}\|f_k\|_{L^2} .
\]
This function has spectrum in $2^k\mathcal C'$. Summing the at most
$2N_0+1$ output blocks, we obtain
\begin{align*}
\sum_jw_j\big\|\dot\Delta_j[W\cdot\na,M_0(D)]f_k\big\|_{L^2}
&\le C\|\widehat W\|_{L^1}w_k\|f_k\|_{L^2},\\
\sum_j2^{j(d/2-1)}\big\|\dot\Delta_j[W\cdot\na,\Lambda]f_k\big\|_{L^2}
&\le C\|\widehat W\|_{L^1}2^{kd/2}\|f_k\|_{L^2} ,
\end{align*}
and $2^{kd/2}=\rho^{-1}w_k$ for $k\ge k_+$. For \textup{(i)},
$\|f_k\cdot\na W\|_{L^2}\le\|\na W\|_{L^\infty}\|f_k\|_{L^2}$, and the same
summation gives the bound $C\|\widehat W\|_{L^1}2^{k(d/2-1)}\|f_k\|_{L^2}$.

\emph{Low input: $k\le k_-$.} Every frequency of $f_k$ has modulus at
most $\kappa_-/2$. Hence all the products listed above have spectrum in the
fixed annulus $\mathcal C_0=\{\kappa_-/2\le|\xi|\le3\kappa_+/2\}$. Therefore
only the indices $j$ of a fixed finite set contribute to the output of such
a product, all output weights are comparable to one there, and $M(D)$ is
bounded on $L^2$ functions with spectrum in $\mathcal C_0$. No cancellation
is needed; we estimate the two halves of each commutator separately. Recall
that $k\le k_-\le0$.

For \textup{(ii)}, Bernstein's inequality and \eqref{eq:W-sizes} give
$\|W\cdot\na f_k\|_{L^2}\le C\|\widehat W\|_{L^1}2^k\|f_k\|_{L^2}$. The second half
$W\cdot\na\dot\Delta_jf_k$ vanishes unless $|j-k|\le1$ and obeys the same
bound. Since $2^k\le1$ and $2^k=2^{k(2-d/2)}2^{k(d/2-1)}\le2^{k(d/2-1)}$,
\begin{align*}
\sum_j2^{j(d/2-1)}\big\|[\dot\Delta_j,W\cdot\na]f_k\big\|_{L^2}
&\le C\|\widehat W\|_{L^1}\bigl(2^k+2^k2^{k(d/2-1)}\bigr)\|f_k\|_{L^2}\\
&\le C\|\widehat W\|_{L^1}2^{k(d/2-1)}\|f_k\|_{L^2} .
\end{align*}
For \textup{(iii)},
\begin{align*}
\|W\cdot\na M(D)f_k\|_{L^2}+\|M(D)(W\cdot\na f_k)\|_{L^2}
&\le C\|\widehat W\|_{L^1}\bigl(2^{k(1+m)}+2^k\bigr)\|f_k\|_{L^2}\\
&\le C\|\widehat W\|_{L^1}2^k\|f_k\|_{L^2}
\le C\|\widehat W\|_{L^1}w_k\|f_k\|_{L^2} ,
\end{align*}
because $w_k=2^{k(d/2-1)}\ge2^k$. This bounds both
\eqref{eq:annular-mult-comm} and \eqref{eq:annular-Lambda-comm} on low
inputs. For \textup{(i)}, H\"older's and Bernstein's inequalities and
\eqref{eq:W-sizes} give
\begin{align*}
\|f_k\cdot\na W\|_{L^2}
&\le\min\bigl\{\|\na W\|_{L^\infty}\|f_k\|_{L^2},\ \|\na W\|_{L^2}\|f_k\|_{L^\infty}\bigr\}\\
&\le C\min\bigl\{\|\widehat W\|_{L^1},\ \|W\|_{L^2}2^{kd/2}\bigr\}\|f_k\|_{L^2} .
\end{align*}
Relative to the weight $2^{k(d/2-1)}$, the coefficient is the quantity $m_k$
of the proof of Lemma~\ref{lem:annular-two-size} (with $A=W$), which is at
most $\theta_d[W]$. This is the only place where $\|W\|_{L^2}$ is used.

\emph{Middle input: $k_-<k<k_+$.} There are finitely many such $k$; the
input weights $2^{k(d/2-1)}$ and $w_k$ are comparable to one, and $M(D)$ is
bounded on these blocks. The products now have spectrum in a fixed ball, so
only outputs $j\le J$ occur, but $j$ may be arbitrarily negative. We use the
divergence forms
\[
W\cdot\na g=\p_\ell(W_\ell\,g),\qquad
f_k\cdot\na W=\p_\ell(f_{k,\ell}\,W),
\]
which hold because $\dv W=0$ and $\dv f_k=0$. Bernstein's inequality and
\eqref{eq:W-sizes} then give, for $j\le J$,
\begin{align*}
\|\dot\Delta_j(W\cdot\na f_k)\|_{L^2}
+\|\dot\Delta_j(W\cdot\na M(D)f_k)\|_{L^2}
&\le C2^j\|\widehat W\|_{L^1}\|f_k\|_{L^2},\\
\|\dot\Delta_j(f_k\cdot\na W)\|_{L^2}
&\le C2^j\|\widehat W\|_{L^1}\|f_k\|_{L^2},\\
\|\dot\Delta_jM(D)(W\cdot\na f_k)\|_{L^2}
&\le C2^{j(1+m)}\|\widehat W\|_{L^1}\|f_k\|_{L^2}
\le C2^j\|\widehat W\|_{L^1}\|f_k\|_{L^2} .
\end{align*}
Since $w_j\le C2^{j(d/2-1)}$ for $j\le J$ and
$\sum_{j\le J}2^{j(d/2-1)}2^j<\infty$, the weighted sums over $j$ of all
these terms are bounded by $C\|\widehat W\|_{L^1}\|f_k\|_{L^2}$. The remaining
half $W\cdot\na\dot\Delta_jf_k$ of the transport commutator vanishes unless
$|j-k|\le1$ and is bounded by $C\|\widehat W\|_{L^1}\|f_k\|_{L^2}$ as well. The
extra factor $2^j$ makes these sums converge without a logarithm, also when
$d=2$.

\emph{Conclusion.} Summing the block estimates over $k$, and using
$\|\widehat W\|_{L^1}\le\theta_d[W]$ in \textup{(i)}, proves
\eqref{eq:annular-adv-low}--\eqref{eq:annular-Lambda-comm}.
\end{proof}

\subsection{\texorpdfstring{\textcolor{black}{Bounds for the coefficients of the prescribed profiles}}{Bounds for the coefficients of the prescribed profiles}}
\label{subsec:background-fourier-sizes}
The background bounds of Proposition~\ref{prop:linear-background} and Cauchy--Schwarz on the Fourier
support imply
\begin{equation}\label{eq:background-fourier-sizes}
\|(U,E)(t)\|_{L^2}\le C\,a_0\log(1/\ee)\,e^{-ct},\qquad
\|(\widehat U,\widehat E)(t)\|_{L^1}
\le C\,\ee^{(d-1)/2}a_0\log(1/\ee)\,e^{-ct}.
\end{equation}
The same estimates hold for every fixed derivative of $U$ and of $E$.
Applying the proof of Lemma~\ref{lem:annular-two-size} to these
upper bounds, all its coefficients, for each of the fields
$A\in\{E,\,U,\,\na U\}$, as well as the coefficient $\theta_d[U]$ and the
norm $\|\widehat U\|_{L^1}$ in Lemma~\ref{lem:annular-commutator}, are bounded by
\begin{equation}\label{eq:mu-background-envelope}
\theta_E(t)=C\,a_0\log(1/\ee)\,e^{-ct}
\begin{cases}
\ee^{1/2}\{1+\log(1/\ee)\},&d=2,\\
\ee^{2/3},&d=3.
\end{cases}
\end{equation}
We keep the notation $\theta_E$, although this envelope now controls
the velocity background as well.
Consequently $\sup_t\theta_E(t)\to0$ as $\ee\to0$ for fixed $a_0>0$,
although $\|E\|_{\widetilde B^{d/2,\infty}_{\rho}}$ and
$\|U\|_{\dot B^{d/2+1}_{2,1}}$ are allowed to grow like
$a_0\log(1/\ee)$.
This is a consequence of the construction of the profiles, not a new
small-data assumption.

With $\overline\theta_E=\sup_{t\ge0}\theta_E(t)$, the definition
\eqref{eq:background-multiplier} of $\mathcal A$ and
\eqref{eq:defect-integrated} give
\begin{equation}\label{eq:Aloc-original}
\int_0^\infty\bigl\{\theta_E(t)+\theta_E(t)^2\bigr\}\,dt
=\|\mathcal A\|_{L^1(0,\infty)}
\le C\,\overline\theta_E\,(1+\overline\theta_E)\longrightarrow0
\qquad(\ee\to0).
\end{equation}
This is the only way in which the size of the background enters the
Gronwall exponent. The quantity
$\int_0^\infty\|\na U(t)\|_{\dot B^{d/2}_{2,1}}dt$, which may be of order
$a_0\log(1/\ee)$, is not needed.

\subsection{\texorpdfstring{\textcolor{black}{Reconstruction of the deformation from the effective variable}}{Reconstruction of the deformation from the effective variable}}
\begin{lemma}[Fourier-localized compatible Hodge estimate]
\label{lem:localized-hodge-before}
Let \(E\) have Fourier support in a fixed annulus and let
\(\theta_E\ge\theta_d[E]\). Assume the Piola and curl compatibility
identities of Lemma~\ref{lem:hodge-background}, with \(g,Q\) defined
by \eqref{eq:g-tau-definition}. There
is a constant \(c_0>0\) such that, if
\begin{align*}
\theta_E+\|\widehat E\|_{L^1}
+\|\tau\|_{\widetilde B^{d/2,\infty}_{\rho}}
\le c_0,
\end{align*}
then
\begin{align}
\|\tau\|_{\widetilde B^{d/2,\infty}_{\rho}}
&\le C\big\{\|g\|_{\widetilde B^{d/2,\infty}_{\rho}}
+\|Q\|_{\widetilde B^{d/2,\infty}_{\rho}}\big\},
\label{eq:localized-hodge-H}\\
\|\tau\|_{\widetilde B^{d/2,1}_{\rho}}
&\le C\big\{\|g\|_{\widetilde B^{d/2,1}_{\rho}}
+\|Q\|_{\widetilde B^{d/2,1}_{\rho}}
+\theta_E\|\tau\|_{\widetilde B^{d/2,\infty}_{\rho}}\big\}.
\label{eq:localized-hodge-D}
\end{align}
\end{lemma}

\begin{proof}
Use the annular multiplication estimates already proved in Lemma~\ref{lem:annular-two-size}.
Apply these bounds with \(A=E\) to the divergence representations
in \eqref{eq:curl-div-form}. The Piola
conditions turn the mixed curl terms into zero-order multipliers of
\(E\tau\) and \(\tau E\); the \(\tau\tau\) term is controlled by the
symmetric hybrid product estimate. Consequently,
\begin{align*}
\|\tau\|_{\widetilde B^{d/2,\infty}_{\rho}}
&\le C\big\{\|g\|_{\widetilde B^{d/2,\infty}_{\rho}}
+\|Q\|_{\widetilde B^{d/2,\infty}_{\rho}}\big\}\\
&\quad+C\big\{\theta_E+
\|\tau\|_{\widetilde B^{d/2,\infty}_{\rho}}\big\}
\|\tau\|_{\widetilde B^{d/2,\infty}_{\rho}},\\
\|\tau\|_{\widetilde B^{d/2,1}_{\rho}}
&\le C\big\{\|g\|_{\widetilde B^{d/2,1}_{\rho}}
+\|Q\|_{\widetilde B^{d/2,1}_{\rho}}\big\}\\
&\quad+C\big\{\|\widehat E\|_{L^1}
+\|\tau\|_{\widetilde B^{d/2,\infty}_{\rho}}\big\}
\|\tau\|_{\widetilde B^{d/2,1}_{\rho}}
+C\theta_E\|\tau\|_{\widetilde B^{d/2,\infty}_{\rho}}.
\end{align*}
Choosing \(c_0\) sufficiently small and absorbing the two
terms containing the unknown norm proves
\eqref{eq:localized-hodge-H}--\eqref{eq:localized-hodge-D}.
\end{proof}

For the mixed component products in the curl divergence formula,
such as \(E_{\ell j}\tau_{ik}\) and \(\tau_{\ell j}E_{ik}\),
use the time-uniform annular
estimate with the two separate bounds
\(\|\widehat E\|_{L^\infty(0,T;L^1)}\) and
\(\|E\|_{L^\infty(0,T;L^2)}\). Inserting
\eqref{eq:background-fourier-sizes} gives
\(\theta_{d,T}[E]\le C\sup_{t\ge0}\theta_E(t)\), uniformly in \(T\).
In dimension two this follows because
\(x(1+\log_+(y/x))\) is nondecreasing in both \(x,y>0\);
the three-dimensional coefficient is likewise nondecreasing.
For each quadratic component product of \(\tau\), the same Bony
estimates as in \eqref{eq:product-sd}--\eqref{eq:product-hybrid} apply
to the sequences of block time suprema. This bounds each product
in the energy time norm by
\(C\|\tau\|_{\widetilde L^\infty_T\widetilde B^{d/2,\infty}_\rho}^2\).
Applying the block Hodge estimate and taking the supremum on each
block before summing, we obtain, with
\(\overline\theta_E=\sup_{t\ge0}\theta_E(t)\),
\begin{align}\label{eq:localized-hodge-CL}
\|\tau\|_{\widetilde L^\infty_T\widetilde B^{d/2,\infty}_{\rho}}
\le{}&C\big\{\|g\|_{\widetilde L^\infty_T\widetilde B^{d/2,\infty}_{\rho}}
+\|Q\|_{\widetilde L^\infty_T\widetilde B^{d/2,\infty}_{\rho}}\big\}\notag\\
&+C\big\{\overline\theta_E+\|\tau\|_{\widetilde L^\infty_T\widetilde B^{d/2,\infty}_{\rho}}\big\}
\|\tau\|_{\widetilde L^\infty_T\widetilde B^{d/2,\infty}_{\rho}}.
\end{align}
This can be absorbed under the corresponding continuity bootstrap.

For the explicit backgrounds, the individual block estimates in the
proof of Proposition~\ref{prop:defect}, taken before summation, yield
\begin{equation}\label{eq:Q-CL-explicit}
\|Q\|_{\widetilde L^\infty(0,\infty;\widetilde B^{d/2,\infty}_{\rho})}
+\|Q\|_{L^1(0,\infty;\widetilde B^{d/2,1}_{\rho})}
\le C\,\ee^{(d-1)/2}a_0^2\log^2(1/\ee).
\end{equation}
Thus the stronger time norm for the background defect is obtained
from the explicit construction rather than assumed.

\section{Proof of the large-background a priori estimate}
\label{sec:stability-proof}

Throughout this section $(U,E)$ is the explicit background of
Proposition~\ref{prop:linear-background}, and $(u,F)$ is a compatible
solution of \eqref{eq:model} in the class \eqref{eq:intro-solution-class} on a time interval $[0,T]$.
\begingroup\color{black} We use the decomposition \eqref{eq:decomposition}, the effective variable in \eqref{eq:intro-effective-perturbation-variable} and the background coefficient in \eqref{eq:background-multiplier}.
The continuity argument controls the energy norms of $v$ and $\tau$; the block estimates give both the energy and dissipation norms of $v$ and $g$. These norms are finite, nondecreasing and continuous in $T$ on the local lifespan. Section~\ref{sec:main-proof} justifies the block identities at critical regularity.
\par\endgroup

\begin{prop}[A priori estimate]\label{prop:apriori}
Let $d=2,3$ and fix $\mu,\eta,\rho>0$ and $a_0>0$. There are constants
$\varepsilon_*>0$ and $C\ge1$, depending only on $d,\mu,\eta,\rho$ and the
fixed dyadic conventions, and a constant $\ee_0>0$, depending in addition
on $a_0$, such that the following holds for all $0<\ee\le\ee_0$. If $T>0$
and
\begingroup\color{black}
\begin{equation}\label{eq:bootstrap-sec5}
 \|v\|_{\widetilde L^\infty_T \dot B^{d/2-1}_{2,1}}+\|\tau\|_{\widetilde L^\infty_T\widetilde B^{d/2,\infty}_{\rho}}\le\varepsilon_*,
\end{equation}
\endgroup
then
\begin{align}\label{eq:large-background-apriori}
&\|v\|_{\widetilde L^\infty_T\dot B^{d/2-1}_{2,1}}
+\mu\|v\|_{L^1_T\dot B^{d/2+1}_{2,1}}
+\|\tau\|_{\widetilde L^\infty_T
\widetilde B^{d/2,\infty}_{\rho}}
+\mu\|g\|_{L^1_T\widetilde B^{d/2,1}_{\rho}}\notag\\
&\quad\le C\exp\!\left(
C\int_0^T\big\{\theta_E(t)+\theta_E(t)^2\big\}\,dt\right)\notag\\
&\qquad\cdot\left\{
\|v_0\|_{\dot B^{d/2-1}_{2,1}}
+\|\tau_0\|_{\widetilde B^{d/2,\infty}_{\rho}}
+\int_0^T\mathcal R(t)\,dt
+\|Q\|_{\widetilde L^\infty_T\widetilde B^{d/2,\infty}_{\rho}}\right\}.
\end{align}
\end{prop}

The proof has five steps. Step~1 derives the effective system for
$(v,g)$. Step~2 bounds its two sources. Step~3 establishes a block energy
identity for a derivative-refined functional. Step~4 integrates it in time
and sums over frequencies, which gives an inequality for \textcolor{black}{the energy and dissipation norms of $(v,g)$}. Step~5
inserts the source bounds, reconstructs $\tau$ from $g$ by the Hodge
estimates of Section~\ref{sec:analytic-tools}, and concludes by Gronwall's
lemma. The final subsection deduces \eqref{eq:intro-global-bound} and
closes the continuity argument.

\emph{Order of the parameters.} We first fix the energy parameter
$\alpha\in(0,1/4]$ and then the small weight $\beta>0$ of Step~4; both
depend only on $\mu,\eta,\rho$. Next we fix the Young parameter $\delta$ of
Step~2, then the radius $\varepsilon_*$, and finally $\ee_0$, which is the
only parameter depending on $a_0$. Generic constants $C$ and $c$ depend on
$d,\mu,\eta,\rho,\alpha,\beta$, but never on $a_0$, $\ee$ or $T$.

\subsection{\texorpdfstring{Step 1: the effective system}{Step 1: the effective system}}
Subtracting the background system \eqref{eq:background} from the full
system gives
\begin{equation}\label{eq:perturbation-system-proof}
\begin{cases}
\p_tv+u\cdot\na v+v\cdot\na U-\mu\Delta v+\na p
=\eta\dv \tau\\
\qquad\displaystyle
+\eta\dv
(E\tau^\top+\tau E^\top+\tau\tau^\top)+R_1,\\
\p_t\tau+u\cdot\na\tau
=\na v+(\na U)\tau+(\na v)E+(\na v)\tau
-v\cdot\na E+R_2,\\
\dv v=0,
\end{cases}
\end{equation}
where $u=U+v$. Set
\begin{align*}
g=\Lambda^{-1}\PP\dv \tau.
\end{align*}
Since $\dv v=0$,
\begin{align*}
\Lambda^{-1}\PP\dv (\na v)
=\Lambda^{-1}\PP\Delta v=-\Lambda v.
\end{align*}
Applying $\PP$ to the first equation in (\ref{eq:perturbation-system-proof}) and $\Lambda^{-1}\PP\dv $ to the second
one yields the system below after also projecting the effective
$g$ equation. Since $v$ and $g$ are solenoidal, this is the
appropriate form of the common-transport linear system.
\begin{equation}\label{eq:effective-perturbation}
\begin{cases}
\p_tv+\PP(u\cdot\na v)+\mu\Lambda^2v-\eta\Lambda g=\mathcal N_1,\\
\p_tg+\PP(u\cdot\na g)+\Lambda v=\mathcal N_2,
\end{cases}
\end{equation}
where
\begin{align}
\mathcal N_1={}&-\PP(v\cdot\na U)
+\eta\PP\dv
(E\tau^\top+\tau E^\top+\tau\tau^\top)
+\PP R_1,
\label{eq:F-source}\\
\mathcal N_2={}&\Lambda^{-1}\PP\dv \big((\na U)\tau+(\na v)E
+(\na v)\tau-v\cdot\na E+R_2\big)
+\PP[u\cdot\na,\Lambda^{-1}\PP\dv ]\tau.
\label{eq:G-source}
\end{align}
Notice that no dyadic cancellation between the elastic terms in
$\mathcal N_1$ and $\mathcal N_2$ is asserted: the second equation is
paired with $g$, not with $\tau$. {The mixed elastic
terms use the annular multiplier estimate, while the quadratic
perturbation term uses hybrid interpolation and Hodge reconstruction.}

\subsection{\texorpdfstring{Step 2: source estimates}{Step 2: source estimates}}
\begin{lemma}[Source estimates]\label{lem:source-estimates}
For every $t\in[0,T]$ and every $\delta\in(0,1]$, the sources in
\eqref{eq:effective-perturbation} satisfy
\begin{align}\label{eq:F-proved}
\|\mathcal N_1\|_{\dot B^{d/2-1}_{2,1}}
\le C\Bigl\{\theta_E
\|v\|_{\dot B^{d/2-1}_{2,1}}
+\theta_E\|\tau\|_{\widetilde B^{d/2,\infty}_{\rho}}
+\|\tau\|_{\widetilde B^{d/2,\infty}_{\rho}}
\|\tau\|_{\widetilde B^{d/2,1}_{\rho}}
+\|R_1\|_{\dot B^{d/2-1}_{2,1}}\Bigr\}.
\end{align}
and
\begin{align}\label{eq:G-proved}
\|\mathcal N_2\|_{\widetilde B^{d/2,\infty}_{\rho}}
&\le C\theta_E
      \|\tau\|_{\widetilde B^{d/2,\infty}_{\rho}}\notag\\
&\quad+C\|\widehat E(t)\|_{L^1}
      \|v\|_{\dot B^{d/2+1}_{2,1}}\notag\\
&\quad+C\|\tau\|_{\widetilde B^{d/2,\infty}_{\rho}}
      \|v\|_{\dot B^{d/2+1}_{2,1}}\notag\\
&\quad+C\theta_E\|v\|_{\dot B^{d/2-1}_{2,1}}
      +C\|R_2\|_{\widetilde B^{d/2,\infty}_{\rho}}\notag\\
&\quad+\delta\|v\|_{\dot B^{d/2+1}_{2,1}}
      +C_\delta\theta_E^2\|v\|_{\dot B^{d/2-1}_{2,1}}.
\end{align}
\end{lemma}

\begin{proof}
\emph{Velocity source \(\mathcal N_1\).}\enspace
Since \(\PP\) is bounded on homogeneous Besov spaces, the first
addendum of \eqref{eq:F-source} is controlled by the annular
advection estimate \eqref{eq:annular-adv-low} of
Lemma~\ref{lem:annular-commutator} (with \(W=U\), \(f=v\)) and
\(\theta_d[U]\le\theta_E\). The critical product law
\eqref{eq:product-sd} would instead charge the large norm
\(\|\na U\|_{\dot B^{d/2}_{2,1}}\). Thus
\begin{align*}
\|\PP(v\cdot\na U)\|_{\dot B^{d/2-1}_{2,1}}
\le C\theta_E\|v\|_{\dot B^{d/2-1}_{2,1}} .
\end{align*}
For the elastic divergence term $\eta\PP\dv (E\tau^\top+\tau E^\top+\tau\tau^\top)$, the two products
containing the annular background \(E\) are estimated by
\eqref{eq:annular-divergence} of Lemma~\ref{lem:annular-two-size}
(\(A=E\), \(\theta=\theta_E\)):
\begin{align*}
\|\eta\PP\dv (E\tau^\top+\tau E^\top)\|_{\dot B^{d/2-1}_{2,1}}
\le C\theta_E\|\tau\|_{\widetilde B^{d/2,\infty}_{\rho}} .
\end{align*}
For \(\tau\tau^\top\), the tame product
\eqref{eq:div-product-correct} of
Lemma~\ref{lem:localized-multiplier} followed by the hybrid
interpolation \eqref{eq:hybrid-interpolation} of
Lemma~\ref{lem:hybrid-interpolation} gives
\begin{align*}
\|\eta\PP\dv (\tau\tau^\top)\|_{\dot B^{d/2-1}_{2,1}}
\le C\|\tau\|_{\dot B^{d/2}_{2,1}}^2
\le C_\rho\|\tau\|_{\widetilde B^{d/2,\infty}_{\rho}}
\|\tau\|_{\widetilde B^{d/2,1}_{\rho}} .
\end{align*}
Finally \(\|\PP R_1\|_{\dot B^{d/2-1}_{2,1}}
\le C\|R_1\|_{\dot B^{d/2-1}_{2,1}}\). Collecting these four bounds
yields \eqref{eq:F-proved}.

\emph{Deformation source \(\mathcal N_2\).}\enspace
The operator \(\Lambda^{-1}\PP\dv \) is an order-zero Fourier
multiplier, hence bounded on \(L^2\) and on the hybrid Besov spaces;
it therefore suffices to estimate the arguments in
\eqref{eq:G-source}. For the background stretching term, the
annular estimate \eqref{eq:annular-H} of
Lemma~\ref{lem:annular-two-size}, applied with \(A=\na U\), gives
\begin{align*}
\|(\na U)\tau\|_{\widetilde B^{d/2,\infty}_{\rho}}
\le C\theta_E
\|\tau\|_{\widetilde B^{d/2,\infty}_{\rho}} .
\end{align*}
For the two background-coupled terms, the annular stretch and
advection bounds \eqref{eq:annular-stretch} and
\eqref{eq:annular-advection} of Lemma~\ref{lem:annular-two-size} give
\begin{align*}
\|(\na v)E\|_{\widetilde B^{d/2,\infty}_{\rho}}
\le C\|\widehat E(t)\|_{L^1}\|v\|_{\dot B^{d/2+1}_{2,1}}
+C\theta_E\|v\|_{\dot B^{d/2}_{2,1}},
\end{align*}
\begin{align*}
\|v\cdot\na E\|_{\widetilde B^{d/2,\infty}_{\rho}}
\le C\|\widehat E(t)\|_{L^1}\|v\|_{\dot B^{d/2}_{2,1}}
+C\theta_E\|v\|_{\dot B^{d/2-1}_{2,1}} .
\end{align*}
The quadratic term is controlled by \eqref{eq:product-hybrid} and
\(\|\na v\|_{\dot B^{d/2}_{2,1}}
\le C\|v\|_{\dot B^{d/2+1}_{2,1}}\):
\begin{align*}
\|(\na v)\tau\|_{\widetilde B^{d/2,\infty}_{\rho}}
\le C\|\tau\|_{\widetilde B^{d/2,\infty}_{\rho}}
\|v\|_{\dot B^{d/2+1}_{2,1}} .
\end{align*}
The defect contributes
\(\|\Lambda^{-1}\PP\dv R_2\|_{\widetilde B^{d/2,\infty}_{\rho}}
\le C\|R_2\|_{\widetilde B^{d/2,\infty}_{\rho}}\). In the commutator we
split \(u=U+v\). The part with \(U\) is estimated by
\eqref{eq:annular-mult-comm} of Lemma~\ref{lem:annular-commutator}, the
part with \(v\) by the degree-zero cases of
Lemma~\ref{lem:multiplier-commutator}:
\begin{align*}
\|\PP[u\cdot\na,\Lambda^{-1}\PP\dv ]\tau\|
_{\widetilde B^{d/2,\infty}_{\rho}}
\le C\bigl(\|\widehat U\|_{L^1}
+\|\na v\|_{\dot B^{d/2}_{2,1}}\bigr)
\|\tau\|_{\widetilde B^{d/2,\infty}_{\rho}} .
\end{align*}
Here \(\|\widehat U\|_{L^1}\le\theta_E\), and the \(\na v\)-part has
the same form as the quadratic term above.
It remains to convert the intermediate norm
\(\|v\|_{\dot B^{d/2}_{2,1}}\), which carries the small coefficients
\(\theta_E\) and \(\|\widehat E(t)\|_{L^1}\le\theta_E\). Interpolation between \(\dot B^{d/2-1}_{2,1}\) and
\(\dot B^{d/2+1}_{2,1}\) followed by Young's inequality gives, for
any \(\delta>0\), the bound \eqref{eq:intermediate-derivative-repair}
displayed below.

The interpolation--Young step used above is
\begin{equation}\label{eq:intermediate-derivative-repair}
C\theta_E\|v\|_{\dot B^{d/2}_{2,1}}
\le{\delta}\|v\|_{\dot B^{d/2+1}_{2,1}}
+{C_\delta}\theta_E^2\|v\|_{\dot B^{d/2-1}_{2,1}}.
\end{equation}
Collecting the bounds proves \eqref{eq:F-proved} and \eqref{eq:G-proved}.
\end{proof}

\subsection{\texorpdfstring{Step 3: the block energy identity}{Step 3: the block energy identity}}
The source estimate \eqref{eq:G-proved} contains the top-order norm
$\|v\|_{\dot B^{d/2+1}_{2,1}}$, and the hybrid energy norm of $g$ carries one
more derivative at high frequencies than the norm of $v$. To capture both,
\begingroup\color{black}
we add to the natural energy $\|\dot\Delta_j v\|_{L^2}^2+\eta\|\dot\Delta_j g\|_{L^2}^2$ a derivative of
$g$ and a cross term. For each $j\in\Z$, fix the same parameter $0<\alpha\le1/4$ and define $\mathcal E_1(j,t)\ge0$ by
\begin{equation}\label{eq:derivative-energy}
\begin{aligned}
 \mathcal E_1^2(j,t)&=\|\dot\Delta_j v\|_{L^2}^2+\eta\|\dot\Delta_j g\|_{L^2}^2+\alpha\mu^2\|\Lambda\dot\Delta_j g\|_{L^2}^2
 -2\alpha\mu(\dot\Delta_j v,\Lambda\dot\Delta_j g)_{L^2}.
\end{aligned}
\end{equation}
Applying $\Lambda$ to the second equation of
\eqref{eq:effective-perturbation} gives
$$\p_t\Lambda g+\PP(u\cdot\na\Lambda g)+\Lambda^2v
=\Lambda\mathcal N_2+\PP[u\cdot\na,\Lambda]g.$$
For the three localized equations, set
\begin{equation}\label{eq:dyadic-sources}
\begin{aligned}
 \mathcal S_j^v&=\dot\Delta_j\mathcal N_1-\PP[\dot\Delta_j,u\cdot\na]v,\\
 \mathcal S_j^g&=\dot\Delta_j\mathcal N_2-\PP[\dot\Delta_j,u\cdot\na]g,\\
 \mathcal S_j^{\Lambda g}&=\Lambda\dot\Delta_j\mathcal N_2+\PP\dot\Delta_j[u\cdot\na,\Lambda]g
                   -\PP[\dot\Delta_j,u\cdot\na]\Lambda g.
\end{aligned}
\end{equation}
Applying $\dot\Delta_j$ to \eqref{eq:effective-perturbation} and the equation for $\Lambda g$ gives
\begin{equation}\label{eq:block-system}
\left\{\begin{aligned}
\p_t\dot\Delta_j v+\PP(u\cdot\na\dot\Delta_j v)+\mu\Lambda^2\dot\Delta_j v-\eta\Lambda\dot\Delta_j g&=\mathcal S_j^v,\\
\p_t\dot\Delta_j g+\PP(u\cdot\na\dot\Delta_j g)+\Lambda\dot\Delta_j v&=\mathcal S_j^g,\\
\p_t\Lambda\dot\Delta_j g+\PP(u\cdot\na\Lambda\dot\Delta_j g)+\Lambda^2\dot\Delta_j v&=\mathcal S_j^{\Lambda g}.
\end{aligned}\right.
\end{equation}
\begin{lemma}[Block energy identity]\label{lem:block-identity}
For each $j\in\Z$, with $\alpha\in(0,1/4]$ fixed and the sources in \eqref{eq:dyadic-sources},
\begin{equation}\label{eq:block-coercivity}
\begin{aligned}
 \mathcal E_1^2(j,t)&\ge\tfrac12\|\dot\Delta_j v\|_{L^2}^2+\eta\|\dot\Delta_j g\|_{L^2}^2+\tfrac{\alpha\mu^2}{2}\|\Lambda\dot\Delta_j g\|_{L^2}^2,\\
 \mathcal E_1(j,t)&\simeq\|\dot\Delta_j v\|_{L^2}+(1+\mu2^j)\|\dot\Delta_j g\|_{L^2}.
\end{aligned}
\end{equation}
Moreover,
\begin{equation}\label{eq:derivative-energy-identity}
\begin{aligned}
 &\frac12\frac d{dt}\mathcal E_1^2(j,t)+(1-\alpha)\mu\|\Lambda \dot\Delta_j v\|_{L^2}^2+\alpha\mu\eta\|\Lambda\dot\Delta_j g\|_{L^2}^2\\
 &\quad=(\mathcal S_j^v,\dot\Delta_j v-\alpha\mu\Lambda\dot\Delta_j g)
 +\eta(\mathcal S_j^g,\dot\Delta_j g)\\
 &\qquad+(\mathcal S_j^{\Lambda g},\alpha\mu^2\Lambda\dot\Delta_j g-\alpha\mu\dot\Delta_j v).
\end{aligned}
\end{equation}
Consequently, with a constant $C$ depending on $\mu,\eta,\alpha$,
\begin{equation}\label{eq:block-rhs}\begin{aligned}&
 \frac12\frac{d}{dt}\mathcal E_1^2(j,t)+(1-\alpha)\mu\|\Lambda \dot\Delta_j v\|_{L^2}^2
 +\alpha\mu\eta\|\Lambda\dot\Delta_j g\|_{L^2}^2\\ &\quad\le C\mathcal E_1(j,t)\bigl(\|\mathcal S_j^v\|_{L^2}+\|\mathcal S_j^g\|_{L^2}+\|\mathcal S_j^{\Lambda g}\|_{L^2}\bigr).\end{aligned}
\end{equation}
\end{lemma}

\begin{proof}
$2\alpha\mu|\int \dot\Delta_j v\cdot \Lambda\dot\Delta_j g|\le\tfrac12\|\dot\Delta_j v\|_{L^2}^2
+2\alpha^2\mu^2\|\Lambda\dot\Delta_j g\|_{L^2}^2$, and $2\alpha^2\le\alpha/2$ for
$\alpha\le1/4$. This is the first part of \eqref{eq:block-coercivity};
the equivalence follows from $\|\Lambda\dot\Delta_j g\|_{L^2}\sim2^j\|\dot\Delta_j g\|_{L^2}$.

The fields $\dot\Delta_j v,\dot\Delta_j g,\Lambda\dot\Delta_j g$ are divergence-free. Hence $\PP$ may be
dropped when a transport term is paired with one of them, and
$\dv u=0$ gives, for $b,b'\in\{\dot\Delta_j v,\dot\Delta_j g,\Lambda\dot\Delta_j g\}$,
\[
\int_{\R^d}(u\cdot\na b)\cdot b\,dx=0,\qquad
\int_{\R^d}(u\cdot\na b)\cdot b'\,dx
+\int_{\R^d}b\cdot(u\cdot\na b')\,dx=0 .
\]
Thus the common transport contributes neither to the diagonal terms
nor to the cross term. Using $\dot\Delta_j\Lambda g=\Lambda\dot\Delta_j g$ and the self-adjointness of
$\Lambda$, the four parts of $\mathcal E_1^2(j,t)$ satisfy
\begin{equation*}
\begin{aligned}
\tfrac12\tfrac d{dt}\|\dot\Delta_j v\|_{L^2}^2+\mu\|\Lambda \dot\Delta_j v\|_{L^2}^2
-\eta\!\int\!\Lambda \dot\Delta_j g\cdot \dot\Delta_j v
&=\int\mathcal S_j^v\cdot \dot\Delta_j v,\\
\tfrac12\tfrac d{dt}\,\eta\|\dot\Delta_j g\|_{L^2}^2
+\eta\!\int\!\Lambda \dot\Delta_j v\cdot \dot\Delta_j g
&=\eta\int\mathcal S_j^g\cdot \dot\Delta_j g,\\
\tfrac12\tfrac d{dt}\,\alpha\mu^2\|\Lambda\dot\Delta_j g\|_{L^2}^2
+\alpha\mu^2\!\int\!\Lambda^2\dot\Delta_j v\cdot \Lambda\dot\Delta_j g
&=\alpha\mu^2\int\mathcal S_j^{\Lambda g}\cdot \Lambda\dot\Delta_j g,\\
-\alpha\mu\tfrac d{dt}\!\int\!\dot\Delta_j v\cdot \Lambda\dot\Delta_j g
-\alpha\mu\|\Lambda \dot\Delta_j v\|_{L^2}^2\\
{}
-\alpha\mu^2\!\int\!\Lambda^2\dot\Delta_j v\cdot \Lambda\dot\Delta_j g
+\alpha\mu\eta\|\Lambda\dot\Delta_j g\|_{L^2}^2
&=-\alpha\mu\int\bigl(\mathcal S_j^v\cdot \Lambda\dot\Delta_j g
+\mathcal S_j^{\Lambda g}\cdot \dot\Delta_j v\bigr).
\end{aligned}
\end{equation*}
Adding the four identities, the linear coupling terms
$\mp\eta\int\Lambda \dot\Delta_j g\cdot \dot\Delta_j v$ of the first two identities cancel, and so do
the third-order terms $\pm\alpha\mu^2\int\Lambda^2\dot\Delta_j v\cdot \Lambda\dot\Delta_j g$ of the last
two. This is \eqref{eq:derivative-energy-identity}. The cross term is
what produces the dissipation $\alpha\mu\eta\|\Lambda\dot\Delta_j g\|_{L^2}^2$ of $g$, at the
price of the harmless loss $\alpha\mu\|\Lambda \dot\Delta_j v\|_{L^2}^2$. Finally
\eqref{eq:block-rhs} follows from the Cauchy--Schwarz inequality and
\eqref{eq:block-coercivity}, which bounds $\|\dot\Delta_j v\|_{L^2}$, $\|\dot\Delta_j g\|_{L^2}$ and
$\mu\|\Lambda\dot\Delta_j g\|_{L^2}$ by $C\mathcal E_1(j,t)$.
\end{proof}
\par\endgroup

\subsection{\texorpdfstring{Step 4: time integration and summation}{Step 4: time integration and summation}}
\begingroup\color{black}
We now integrate \eqref{eq:block-rhs} and sum over the frequencies. By \eqref{eq:dyadic-sources} and Bernstein's inequality,
\begin{align*}
 &\|\mathcal S_j^v\|_{L^2}+\|\mathcal S_j^g\|_{L^2}+\|\mathcal S_j^{\Lambda g}\|_{L^2}\\
 &\quad\le C\bigl(\|\dot\Delta_j\mathcal N_1\|_{L^2}+(1+\mu2^j)\|\dot\Delta_j\mathcal N_2\|_{L^2}\bigr)\\
 &\qquad+C\sum_{f\in\{v,g,\Lambda g\}}\|[\dot\Delta_j,u\cdot\na]f\|_{L^2}
 +C\|\dot\Delta_j[u\cdot\na,\Lambda]g\|_{L^2}.
\end{align*}
\textbf{Dissipation on a block.} By Bernstein's inequality and the upper
bound $\mathcal E_1(j,t)\le C(1+\mu2^j)(\|\dot\Delta_j v\|_{L^2}+\|\dot\Delta_j g\|_{L^2})$,
\begin{equation}\label{eq:block-dissipation}
\frac{(1-\alpha)\mu\|\Lambda \dot\Delta_j v\|_{L^2}^2
+\alpha\mu\eta\|\Lambda\dot\Delta_j g\|_{L^2}^2}{\mathcal E_1(j,t)}
\ge c\,\frac{2^{2j}}{1+\mu2^j}\bigl(\|\dot\Delta_j v\|_{L^2}+\|\dot\Delta_j g\|_{L^2}\bigr)=:D_j ,
\end{equation}
where the quotient is set to zero on a zero block. Dividing
\eqref{eq:block-rhs} by $(\mathcal E_1^2(j,t)+\zeta^2)^{1/2}$, integrating in
time and letting $\zeta\downarrow0$ (monotone convergence in the
dissipative term), we obtain for every $t\in[0,T]$
\begin{equation}\label{eq:block-integrated}
\mathcal E_1(j,t)+\int_0^tD_j\,ds
\le\mathcal E_1(j,0)+C\int_0^t\bigl(\|\mathcal S_j^v\|_{L^2}+\|\mathcal S_j^g\|_{L^2}+\|\mathcal S_j^{\Lambda g}\|_{L^2}\bigr)\,ds .
\end{equation}

\textbf{Summation.} Take the supremum over $t\in[0,T]$ in
\eqref{eq:block-integrated}, multiply by $2^{j(d/2-1)}$ and sum over
$j\in\Z$. On the left we use \eqref{eq:block-coercivity} and
\[
\min\{1,\mu/\rho\}\max\{1,\rho 2^j\}
\le 1+\mu 2^j\le(1+\mu/\rho)\max\{1,\rho 2^j\},
\]
so that $2^{j(d/2-1)}(1+\mu2^j)$ is equivalent to the weight of
$\widetilde B^{d/2,\infty}_\rho$. Choose $J_\rho$ with $\rho2^{J_\rho}\le1<\rho2^{J_\rho+1}$. With the weight $2^{j(d/2-1)}$, the quantity $D_j$
controls $2^{j(d/2+1)}(\|\dot\Delta_j v\|_{L^2}+\|\dot\Delta_j g\|_{L^2})$ for $j\le J_\rho$ and
$2^{jd/2}(\|\dot\Delta_j v\|_{L^2}+\|\dot\Delta_j g\|_{L^2})$ for $j>J_\rho$. For $g$ these are exactly \endgroup
the weights of $\widetilde B^{d/2,1}_\rho$. For $v$ the high-frequency
weight is one derivative short of $\dot B^{d/2+1}_{2,1}$; this is repaired
below. On the right we split $u=U+v$ in every commutator. For the
part with $v$ we use \eqref{eq:commutator-standard} (with $a=v$,
$s=d/2-1$) and Lemma~\ref{lem:multiplier-commutator} for $M(D)=\Lambda$.
For the part with the large background $U$ we use
\eqref{eq:annular-transport-comm} and \eqref{eq:annular-Lambda-comm} of
Lemma~\ref{lem:annular-commutator}, whose coefficient is
$\|\widehat U\|_{L^1}$ instead of $\|\na U\|_{\dot B^{d/2}_{2,1}}$. This
gives, for $f\in\{v,g,\Lambda g\}$,
\begin{equation}\label{eq:transport-commutators-repaired}
\begin{aligned}
\sum_j2^{j(d/2-1)}\|[\dot\Delta_j,u\cdot\na]f\|_{L^2}
&\le C\bigl(\|\widehat U\|_{L^1}
+\|\na v\|_{\dot B^{d/2}_{2,1}}\bigr)\|f\|_{\dot B^{d/2-1}_{2,1}},\\
\|[u\cdot\na,\Lambda]g\|_{\dot B^{d/2-1}_{2,1}}
&\le C\bigl(\|\widehat U\|_{L^1}
+\|\na v\|_{\dot B^{d/2}_{2,1}}\bigr)
\|g\|_{\widetilde B^{d/2,\infty}_{\rho}},
\end{aligned}
\end{equation}
\begingroup\color{black}
and $\|\Lambda g\|_{\dot B^{d/2-1}_{2,1}}\simeq\|g\|_{\dot B^{d/2}_{2,1}}
\le C\|g\|_{\widetilde B^{d/2,\infty}_{\rho}}$. Hence
\begin{equation}\label{eq:sigma-sum}
\begin{aligned}
 &\sum_j2^{j(d/2-1)}\bigl(\|\mathcal S_j^v\|_{L^2}+\|\mathcal S_j^g\|_{L^2}+\|\mathcal S_j^{\Lambda g}\|_{L^2}\bigr)\\
 &\quad\le C\Bigl\{\|\mathcal N_1\|_{\dot B^{d/2-1}_{2,1}}
 +\|\mathcal N_2\|_{\widetilde B^{d/2,\infty}_{\rho}}\\
 &\qquad+\bigl(\|\widehat U\|_{L^1}+\|\na v\|_{\dot B^{d/2}_{2,1}}\bigr)
\bigl(\|v\|_{\dot B^{d/2-1}_{2,1}}
+\|g\|_{\widetilde B^{d/2,\infty}_{\rho}}\bigr)\Bigr\}.
\end{aligned}
\end{equation}

\textbf{High-frequency velocity.} Pairing the first equation of
\eqref{eq:block-system} with $\dot\Delta_j v$, and arguing as for
\eqref{eq:block-integrated}, we get for every $j$ and $t\in[0,T]$
\[
\|\dot\Delta_j v(t)\|_{L^2}+c\mu2^{2j}\int_0^t\|\dot\Delta_j v\|_{L^2}\,ds
\le\|\dot\Delta_j v(0)\|_{L^2}+\int_0^t\bigl(C\eta2^j\|\dot\Delta_j g\|_{L^2}
+\|\mathcal S_j^v\|_{L^2}\bigr)\,ds .
\]
Multiply by $\beta2^{j(d/2-1)}$ and sum over $j>J_\rho$. The term
$\beta C\eta\sum_{j>J_\rho}2^{jd/2}\|\dot\Delta_j g\|_{L^2}$ is at most half of the
high-frequency dissipation of $g$ obtained above, provided $\beta$ is small
(depending on $\mu,\eta,\rho$). Adding the result to the summed form of
\eqref{eq:block-integrated} recovers the full norm
$\|v\|_{L^1_T\dot B^{d/2+1}_{2,1}}$.

Altogether, since all summands are nonnegative, and since
$\mathcal E_1(j,0)\le C(\|\dot\Delta_jv_0\|_{L^2}
+(1+\mu2^j)\|\dot\Delta_jg(0)\|_{L^2})$ with $g(0)$ an order-zero multiplier
of $\tau_0$, we have proved:
\par\endgroup

\begin{lemma}[Integrated energy inequality]\label{lem:integrated-energy}
For every $T$ in the local lifespan,
\begingroup\color{black}
\begin{equation}\label{eq:integrated-energy}
\begin{aligned}
&\|v\|_{\widetilde L^\infty_T\dot B^{d/2-1}_{2,1}}
+\|g\|_{\widetilde L^\infty_T\widetilde B^{d/2,\infty}_{\rho}}
+\|v\|_{L^1_T\dot B^{d/2+1}_{2,1}}
+\|g\|_{L^1_T\widetilde B^{d/2,1}_{\rho}}\\
&\quad\le C\bigl(\|v_0\|_{\dot B^{d/2-1}_{2,1}}
+\|\tau_0\|_{\widetilde B^{d/2,\infty}_{\rho}}\bigr)\\
&\qquad+C\int_0^T\Bigl\{\|\mathcal N_1\|_{\dot B^{d/2-1}_{2,1}}
+\|\mathcal N_2\|_{\widetilde B^{d/2,\infty}_{\rho}}\\
&\qquad\quad+\bigl(\|\widehat U\|_{L^1}+\|\na v\|_{\dot B^{d/2}_{2,1}}\bigr)
\bigl(\|v\|_{\dot B^{d/2-1}_{2,1}}
+\|g\|_{\widetilde B^{d/2,\infty}_{\rho}}\bigr)\Bigr\}\,dt .
\end{aligned}
\end{equation}
\par\endgroup

\end{lemma}
No smallness has been used so far. Note that
\eqref{eq:integrated-energy} bounds the Chemin--Lerner norms directly, so
that no separate pointwise-in-time energy inequality is needed.

\subsection{\texorpdfstring{Step 5: Hodge reconstruction, absorption and Gronwall}{Step 5: Hodge reconstruction, absorption and Gronwall}}
Assume now \textcolor{black}{\eqref{eq:bootstrap-sec5}} and $\ee\le\ee_0$. Since
$\|\tau(t)\|_{\widetilde B^{d/2,\infty}_\rho}\le\|\tau\|_{\widetilde L^\infty_T\widetilde B^{d/2,\infty}_\rho}$ for $t\le T$, and
$\sup_t(\theta_E(t)+\|\widehat E(t)\|_{L^1})\to0$ as $\ee\to0$ by
\eqref{eq:background-fourier-sizes}--\eqref{eq:mu-background-envelope},
the hypothesis of Lemma~\ref{lem:localized-hodge-before} holds at every
time once $\varepsilon_*$ and $\ee_0$ are small. Hence, for $t\in[0,T]$,
\begin{align}
\|\tau\|_{\widetilde B^{d/2,\infty}_{\rho}}
&\le C\big\{\|g\|_{\widetilde B^{d/2,\infty}_{\rho}}
+\|\Lambda^{-1}\mathcal Q^E\|_{\widetilde B^{d/2,\infty}_{\rho}}\big\},
\label{eq:hodge-H-used}\\
\|\tau\|_{\widetilde B^{d/2,1}_{\rho}}
&\le C\big\{\|g\|_{\widetilde B^{d/2,1}_{\rho}}
+\|\Lambda^{-1}\mathcal Q^E\|_{\widetilde B^{d/2,1}_{\rho}}
+\theta_E\|\tau\|_{\widetilde B^{d/2,\infty}_{\rho}}\big\}.
\label{eq:hodge-D-used}
\end{align}
We also use $\|\widehat U(t)\|_{L^1}\le\theta_E(t)$,
$\|\na v\|_{\dot B^{d/2}_{2,1}}\le C\|v\|_{\dot B^{d/2+1}_{2,1}}$ and
$\|v(t)\|_{\dot B^{d/2-1}_{2,1}}
+\|g(t)\|_{\widetilde B^{d/2,\infty}_\rho}\le C\bigl(\|v(t)\|_{\dot B^{d/2-1}_{2,1}}+\|\tau(t)\|_{\widetilde B^{d/2,\infty}_\rho}\bigr)\le C\varepsilon_*$.

\begingroup\color{black}
Insert \eqref{eq:F-proved} and \eqref{eq:G-proved} into \eqref{eq:integrated-energy}.
By \eqref{eq:hodge-H-used} and $\mathcal A=\theta_E+\theta_E^2$,
\begin{align*}
 &(\theta_E+C_\delta\theta_E^2)\|v\|_{\dot B^{d/2-1}_{2,1}}
 +\theta_E\bigl(\|g\|_{\widetilde B^{d/2,\infty}_\rho}+\|\tau\|_{\widetilde B^{d/2,\infty}_\rho}\bigr)\\
 &\quad\le C_\delta\mathcal A(t)\bigl(\|v\|_{\dot B^{d/2-1}_{2,1}}+\|g\|_{\widetilde B^{d/2,\infty}_\rho}\bigr)
 +C\mathcal A(t)\|\Lambda^{-1}\mathcal Q^E\|_{\widetilde B^{d/2,\infty}_\rho}.
\end{align*}
For the quadratic elastic term, multiply \eqref{eq:hodge-D-used} by $\|\tau\|_{\widetilde B^{d/2,\infty}_\rho}$ and use \eqref{eq:bootstrap-sec5}, \eqref{eq:hodge-H-used} and \eqref{eq:A-R}:
\begin{align*}
 &\|\tau\|_{\widetilde B^{d/2,\infty}_{\rho}}\|\tau\|_{\widetilde B^{d/2,1}_{\rho}}\\
 &\quad\le C\varepsilon_*\bigl(\|g\|_{\widetilde B^{d/2,1}_{\rho}}+\|\Lambda^{-1}\mathcal Q^E\|_{\widetilde B^{d/2,1}_{\rho}}+\theta_E\|\tau\|_{\widetilde B^{d/2,\infty}_{\rho}}\bigr)\\
 &\quad\le C\varepsilon_*\|g\|_{\widetilde B^{d/2,1}_{\rho}}+C\mathcal R(t)+C\theta_E\bigl(\|g\|_{\widetilde B^{d/2,\infty}_{\rho}}+\|\Lambda^{-1}\mathcal Q^E\|_{\widetilde B^{d/2,\infty}_{\rho}}\bigr).
\end{align*}
For the stretching terms and the commutators with $v\cdot\na$, we have
\begin{align*}
 &\bigl(\|\widehat E\|_{L^1}+\|\tau\|_{\widetilde B^{d/2,\infty}_\rho}+\delta\bigr)\|v\|_{\dot B^{d/2+1}_{2,1}}
 \le (\overline\theta_E+\varepsilon_*+\delta)\|v\|_{\dot B^{d/2+1}_{2,1}},\\
 &\|\na v\|_{\dot B^{d/2}_{2,1}}\bigl(\|v\|_{\dot B^{d/2-1}_{2,1}}+\|g\|_{\widetilde B^{d/2,\infty}_\rho}\bigr)
 \le C\varepsilon_*\|v\|_{\dot B^{d/2+1}_{2,1}}.
\end{align*}
Finally, \eqref{eq:A-R} gives
\[
 \|R_1\|_{\dot B^{d/2-1}_{2,1}}+\|R_2\|_{\widetilde B^{d/2,\infty}_\rho}+\|\Lambda^{-1}\mathcal Q^E\|_{\widetilde B^{d/2,1}_\rho}\le\mathcal R(t).
\]
\par\endgroup

Thus the complete background norm is never required to be small:
only the coefficients $\|\widehat E\|_{L^1}$, $\delta$ and $\varepsilon_*$,
which multiply the top-order norms, are absorbed. The large norms
$\|\na U\|_{\dot B^{d/2}_{2,1}}$ and $\|E\|_{\widetilde B^{d/2,\infty}_\rho}$
do not appear at all: the background enters the Gronwall coefficient only
through $\theta_E$. Choosing first $\delta$, then $\varepsilon_*$ and $\ee_0$, so
that the absorbed terms amount to at most half of the dissipative part of
\begingroup\color{black}
the left-hand side of \eqref{eq:integrated-energy}, and using
\[
 \|v(t)\|_{\dot B^{d/2-1}_{2,1}}+\|g(t)\|_{\widetilde B^{d/2,\infty}_\rho}
 \le \|v\|_{\widetilde L^\infty_t\dot B^{d/2-1}_{2,1}}
+\|g\|_{\widetilde L^\infty_t\widetilde B^{d/2,\infty}_{\rho}},
\]
we arrive at
\begin{equation}\label{eq:pre-gronwall}
\begin{aligned}
&\|v\|_{\widetilde L^\infty_T\dot B^{d/2-1}_{2,1}}
+\|g\|_{\widetilde L^\infty_T\widetilde B^{d/2,\infty}_{\rho}}
+\|v\|_{L^1_T\dot B^{d/2+1}_{2,1}}
+\|g\|_{L^1_T\widetilde B^{d/2,1}_{\rho}}\\
&\quad\le C\bigl(\|v_0\|_{\dot B^{d/2-1}_{2,1}}+\|\tau_0\|_{\widetilde B^{d/2,\infty}_\rho}\bigr)+C\int_0^T\mathcal R(t)\,dt\\
&\qquad+C\|\Lambda^{-1}\mathcal Q^E\|_{\widetilde L^\infty_T\widetilde B^{d/2,\infty}_\rho}\int_0^T\mathcal A(t)\,dt\\
&\qquad+C\int_0^T\mathcal A(t)\bigl(\|v\|_{\widetilde L^\infty_t\dot B^{d/2-1}_{2,1}}
+\|g\|_{\widetilde L^\infty_t\widetilde B^{d/2,\infty}_{\rho}}\bigr)\,dt.
\end{aligned}
\end{equation}

\emph{Gronwall.} The sum of the four norms on the left is nondecreasing and finite. The first three terms on the right are nondecreasing in $T$. Bounding the two norms under the last integral by the entire left-hand side evaluated at $t$, we apply Gronwall's lemma in integral form. Using $x\le e^x$ for $x=\int_0^T\mathcal A(t)\,dt$ yields
\begin{equation}\label{eq:Y-bound}
\begin{aligned}
&\|v\|_{\widetilde L^\infty_T\dot B^{d/2-1}_{2,1}}
+\|g\|_{\widetilde L^\infty_T\widetilde B^{d/2,\infty}_{\rho}}
+\|v\|_{L^1_T\dot B^{d/2+1}_{2,1}}
+\|g\|_{L^1_T\widetilde B^{d/2,1}_{\rho}}\\
&\quad\le C\exp\!\Bigl(C\int_0^T\mathcal A(t)\,dt\Bigr)\\
&\qquad\times\Bigl\{\|v_0\|_{\dot B^{d/2-1}_{2,1}}
+\|\tau_0\|_{\widetilde B^{d/2,\infty}_{\rho}}
+\int_0^T\mathcal R\,dt
+\|\Lambda^{-1}\mathcal Q^E\|_{\widetilde L^\infty_T\widetilde B^{d/2,\infty}_{\rho}}\Bigr\}.
\end{aligned}
\end{equation}
\par\endgroup

\emph{Recovering $\tau$.} The time-uniform Hodge estimate
\eqref{eq:localized-hodge-CL} together with \eqref{eq:bootstrap-sec5} gives
\begin{align*}
\|\tau\|_{\widetilde L^\infty_T\widetilde B^{d/2,\infty}_{\rho}}
&\le C\big\{\|g\|_{\widetilde L^\infty_T\widetilde B^{d/2,\infty}_{\rho}}
+\|\Lambda^{-1}\mathcal Q^E\|_{\widetilde L^\infty_T\widetilde B^{d/2,\infty}_{\rho}}\big\}\\
&\quad+C\big\{\overline\theta_E+\varepsilon_*\big\}
\|\tau\|_{\widetilde L^\infty_T\widetilde B^{d/2,\infty}_{\rho}} ,
\end{align*}
and its last term is absorbed for small $\varepsilon_*$ and $\ee_0$.
Combined with \eqref{eq:Y-bound}, this gives
\eqref{eq:large-background-apriori} and completes the proof of
Proposition~\ref{prop:apriori}.

\subsection{\texorpdfstring{Conclusion: the bound \eqref{eq:intro-global-bound} and the continuity argument}{Conclusion: the global bound and the continuity argument}}
By \eqref{eq:Aloc-original}, the exponent in
\eqref{eq:large-background-apriori} is $C\int_0^T\mathcal A(t)\,dt
\le C\|\mathcal A\|_{L^1(0,\infty)}$, which is at most $C$ after decreasing
$\ee_0$ so that $\|\mathcal A\|_{L^1(0,\infty)}\le1$. Thus the exponential
factor is bounded by a constant independent of $a_0$, $\ee$ and $T$. Proposition
\ref{prop:defect} and \eqref{eq:Q-CL-explicit} give
\begin{align*}
\int_0^\infty\mathcal R(t)\,dt
+\|\Lambda^{-1}\mathcal Q^E\|_{\widetilde L^\infty(0,\infty;\widetilde B^{d/2,\infty}_{\rho})}
\le C\ee^{(d-1)/2}a_0^2\log^2(1/\ee).
\end{align*}
Choose $C_1\ge1$ and $C_3$ to dominate the resulting constants;
they are independent of $a_0$, $\ee$ and $T$. Let $a_0>0$ be arbitrary and
$\ee\le\ee_0$. Then
Proposition~\ref{prop:apriori} shows that \eqref{eq:intro-global-bound}
\begingroup\color{black}
holds for every $T$ in the lifespan satisfying \eqref{eq:bootstrap-sec5}.

The left-hand side of \eqref{eq:intro-global-bound} dominates the sum of the two norms in \eqref{eq:bootstrap-sec5}. Take
$c_*\le\varepsilon_*/(4C_1)$ and decrease $\ee_0$, depending on $a_0$, so
that $C_1C_3\ee^{(d-1)/2}a_0^2\log^2(1/\ee)\le\varepsilon_*/4$ for
$\ee\le\ee_0$. Under \eqref{eq:intro-smallness} the right-hand side of
\eqref{eq:intro-global-bound} is then at most $\varepsilon_*/2$. In
particular $\|v_0\|_{\dot B^{d/2-1}_{2,1}}
+\|\tau_0\|_{\widetilde B^{d/2,\infty}_\rho}\le c_*\le\varepsilon_*/2$,
and whenever \eqref{eq:bootstrap-sec5} holds we have the improved bound
\[
\|v\|_{\widetilde L^\infty_T\dot B^{d/2-1}_{2,1}}
+\|\tau\|_{\widetilde L^\infty_T\widetilde B^{d/2,\infty}_{\rho}}\le\varepsilon_*/2.
\]
Since both norms are continuous and nondecreasing on the local lifespan (Section~\ref{sec:main-proof}), the set of times satisfying \eqref{eq:bootstrap-sec5} is both closed and open in the lifespan and contains zero. Therefore \eqref{eq:intro-global-bound} holds on the whole lifespan of the critical solution.
\par\endgroup

\section{Local existence and global continuation}
\label{sec:main-proof}
\label{sec:localized-closure}
\par\medskip\noindent\textbf{Local solution and justification of the energy tests.}\enspace
{Theorem~1.1 of Zhang--Fang \cite{ZhangFang}} gives a unique local solution in
\eqref{eq:intro-solution-class} in both dimensions. Its initial
constraints, including \(\det F_0=1\), are imposed in
Theorem~\ref{thm:large}. The rescaling
\(t'=\sqrt\eta\,t\), \(u'=u/\sqrt\eta\), \(p'=p/\eta\)
normalizes the elastic coefficient to one, replaces \(\mu\) by
\(\mu/\sqrt\eta\), and leaves \(F\) unchanged.
The determinant, Piola, and commuting-column identities are preserved
(see Lemmas~2.1--2.3 of \cite{ZhangFang}).

Fix a compact subinterval \([0,T]\) of the local lifespan.
The velocity regularity implies \(\na u\in L^1_T\dot B^{d/2}_{2,1}\)
and \(u\in L^1_T\dot B^{d/2}_{2,1}\), since
\begin{align*}
\|u\|_{L^1_T\dot B^{d/2}_{2,1}}
\le T^{1/2}\|u\|_{L^\infty_T\dot B^{d/2-1}_{2,1}}^{1/2}
\|u\|_{L^1_T\dot B^{d/2+1}_{2,1}}^{1/2}.
\end{align*}
In the equation
\(\p_t(F-I)+u\cdot\na(F-I)=\na u+(\na u)(F-I)\),
the source belongs to \(L^1_T\dot B^{d/2-1}_{2,1}\cap
L^1_T\dot B^{d/2}_{2,1}\). For the first index use
\(\na u\in L^1_T\dot B^{d/2-1}_{2,1}\) and
\(F-I\in L^\infty_T\dot B^{d/2}_{2,1}\) in \eqref{eq:product-sd};
for the second use \eqref{eq:product-rd}. The dyadic transport
estimate at both indices (obtained by summing
\eqref{eq:commutator-standard} after taking the block time supremum)
therefore propagates the initial hybrid norm and gives
\(F-I\in\widetilde L^\infty_T\widetilde B^{d/2,\infty}_{\rho}
\cap C([0,T];\widetilde B^{d/2,\infty}_{\rho})\).
One can apply the transport estimate to the linear equation with
its given source and identify the resulting solution with \(F-I\)
by uniqueness of transport in \(\dot B^{d/2}_{2,1}\).
Subtracting the smooth background gives the same time regularity
for \(\tau\).

Now \(\mathcal N_1\in L^1_T\dot B^{d/2-1}_{2,1}\) and
\(\mathcal N_2\in L^1_T\widetilde B^{d/2,\infty}_{\rho}\)
by \eqref{eq:F-proved}--\eqref{eq:G-proved}, without invoking the
bootstrap: for integrability alone,
\(\|\tau\|_{\widetilde B^{d/2,1}_{\rho}}
\le C_\rho\|\tau\|_{\widetilde B^{d/2,\infty}_{\rho}}\).
The commutator terms are integrable by
\eqref{eq:commutator-standard} and
\eqref{eq:transport-commutators-repaired}.
For each fixed \(j\), the localized equations hence have
\textcolor{black}{\(\p_t\dot\Delta_j v,\p_t\dot\Delta_j g,\p_t\Lambda\dot\Delta_j g\in L^1_T L^2\)}:
linear multipliers are bounded on each block, and the common
transport terms are in \(L^1_T L^2\) because
\(u\in L^1_TL^\infty\) and spatial derivatives of each fixed
block are bounded in \(L^\infty_TL^2\).
The Hilbert-space product rule and the divergence-free integration
by parts thus justify the quadratic identities on the critical
solution itself. Divide first by the regularized block amplitudes,
integrate in time, and pass to the limit in each block; sum finite
sets of blocks first and pass to all blocks using the integrable
source bounds and nonnegativity of the dissipation. The
Chemin--Lerner norm of \(\tau\) varies continuously with \(T\)
on compact local intervals: each block is continuous and the
weighted series of block suprema has uniformly small tails there.
The same argument applies to the Chemin--Lerner norm of $v$ \textcolor{black}{and to the norms on the left of \eqref{eq:integrated-energy}}. This justifies the continuity argument in
Section~\ref{sec:stability-proof}, giving \eqref{eq:intro-global-bound}
on the critical lifespan.

\par\medskip\noindent\textbf{Continuation at a finite endpoint.}\enspace
If the maximal critical lifespan \(T_*\) were finite, the uniform
a priori bound \eqref{eq:intro-global-bound} holds with a constant
independent of every \(T<T_*\). Since \(u=U+v\), the background
decay \eqref{eq:linear-decay} and the fixed-annulus equivalence of
Sobolev and Besov norms give
\begin{align*}
\|u\|_{L^\infty(0,T_*;\dot B^{d/2-1}_{2,1})}
&\le \|U\|_{L^\infty(0,T_*;\dot B^{d/2-1}_{2,1})}
+\|v\|_{L^\infty(0,T_*;\dot B^{d/2-1}_{2,1})}<\infty,\\
\|u\|_{L^1(0,T_*;\dot B^{d/2+1}_{2,1})}
&\le \|U\|_{L^1(0,T_*;\dot B^{d/2+1}_{2,1})}
+\|v\|_{L^1(0,T_*;\dot B^{d/2+1}_{2,1})}<\infty.
\end{align*}
Moreover, the elementary hybrid embedding of
Lemma~\ref{lem:hybrid-interpolation} gives
\begin{align*}
\|\tau(t)\|_{\dot B^{d/2}_{2,1}}
\le C_\rho\|\tau(t)\|_{\widetilde B^{d/2,\infty}_{\rho}}.
\end{align*}
Because \(F-I=E+\tau\), \eqref{eq:linear-decay} and
\eqref{eq:intro-global-bound} therefore imply
\begin{align*}
\|F-I\|_{L^\infty(0,T_*;\dot B^{d/2}_{2,1})}
\le \|E\|_{L^\infty(0,T_*;\dot B^{d/2}_{2,1})}
+C_\rho\|\tau\|_{L^\infty(0,T_*;
\widetilde B^{d/2,\infty}_{\rho})}<\infty.
\end{align*}
Thus
\begin{align*}
u\in L^\infty(0,T_*;\dot B^{d/2-1}_{2,1})
\cap L^1(0,T_*;\dot B^{d/2+1}_{2,1}),\qquad
F-I\in L^\infty(0,T_*;\dot B^{d/2}_{2,1}).
\end{align*}
The projected velocity forcing is integrable in
\(\dot B^{d/2-1}_{2,1}\): the convection is bounded by
\(C\|u\|_{\dot B^{d/2}_{2,1}}^2\), integrable by interpolation,
and the stress is bounded by
\(C(\|F-I\|_{\dot B^{d/2}_{2,1}}+\|F-I\|_{\dot B^{d/2}_{2,1}}^2)\).
Strong continuity of the heat semigroup and dominated convergence
in the Duhamel integral give the strong terminal trace of \(u\).
{For \(F-I\), we establish the trace directly. We have
\(\na u\in L^1(0,T_*;\dot B^{d/2}_{2,1})\) and
\(\na u+(\na u)(F-I)\in L^1(0,T_*;\dot B^{d/2}_{2,1})\).
The transport estimate at index $d/2$ therefore gives
\[
\sum_j 2^{jd/2}\sup_{t<T_*}\|\dot\Delta_j(F-I)(t)\|_{L^2}<\infty
\]
by monotone convergence from $T<T_*$. For every fixed $j$,
the localized equation gives
\begin{align*}
\|\p_t\dot\Delta_j(F-I)\|_{L^2}
&\le C2^j\|u\|_{L^\infty}\|\dot\Delta_j(F-I)\|_{L^2}\\
&\quad+\|[\dot\Delta_j,u\cdot\na](F-I)\|_{L^2}
+\|\dot\Delta_j((\na u)F)\|_{L^2} .
\end{align*}
The first term is integrable by velocity interpolation on the finite
interval, the second by \eqref{eq:commutator-standard}, and the last
by the source bound above. Each block thus has an $L^2$ limit.
The summable block suprema control both tails uniformly, so the
Cauchy criterion gives a strong trace in $\dot B^{d/2}_{2,1}$.}

The divergence constraints pass to the traces in distributions.
The terminal determinant is one by the embedding
\(\dot B^{d/2}_{2,1}\hookrightarrow L^\infty\).
For the commuting-column identity, write each differentiated
product as a divergence using Piola, as in the proof of
Lemma~\ref{lem:hodge-background}; the products then converge
in distributions by strong convergence in the Besov algebra.

Apply the same local theorem with the terminal data at \(T_*\).
The old and new solutions have equal strong traces at \(T_*\), so
their concatenation has no interface term in the distributional time
derivatives. The continuous critical norms and the time-integrable
velocity norm agree with the required local class across the interface.
The concatenation thus extends the solution past \(T_*\), contradicting
maximality. Local uniqueness yields uniqueness on every finite interval
by restarting at times where two solutions have the same data.

Together with \eqref{eq:intro-global-bound} and the initial norm
estimate \eqref{eq:large-critical} and the reverse triangle inequality, this proves
Theorem~\ref{thm:large}.

\section*{Acknowledgments}

Y. Dai was partially supported by the National Natural Science Foundation of China (No. 12401294), the National Key R\&D Program of China (No. 2021YFA1002900), the Natural Science Foundation of Fujian Province (No. 2024J08067), and the Distinguished Young Scholar (Chengyi Scholar) of Jimei University, China.

Y. Wang was partially supported by National Key R\&D Program of China (No. 2021YFA1002900) and Guangdong Provincial Key Laboratory of Applied Mathematics and Artificial Intelligence (No. 2026B1212020015). 

J. Wu was partially supported by the National Science Foundation of the United States under DMS 2104682 and DMS 2309748.

\end{document}